\documentclass[11pt]{article} % use larger type; default would be 10pt
\usepackage[utf8]{inputenc} % set input encoding (not needed with XeLaTeX)

\usepackage[margin=1.25in]{geometry} % to change the page dimensions
\usepackage{graphicx} % support the \includegraphics command and options
\usepackage{booktabs} % for much better looking tables
\usepackage{array} % for better arrays (eg matrices) in maths
\usepackage{paralist} % very flexible & customisable lists (eg. enumerate/itemize, etc.)
\usepackage{verbatim} % adds environment for commenting out blocks of text & for better verbatim
\usepackage{mathrsfs} 
\usepackage{amssymb}
\usepackage{amsthm}
\usepackage{amsmath,amsfonts,amssymb}
\usepackage{esint}
\usepackage{graphics}
\usepackage{enumerate}
\usepackage{mathtools}
\usepackage{xfrac}
\usepackage{bbm}
\usepackage{subcaption}
\usepackage{stmaryrd} % \llbracket

\let\oldsquare\square % Must go before mathabx

\usepackage{mathabx}

\renewcommand{\square}{\oldsquare}

\usepackage{tocloft}

\usepackage[usenames,dvipsnames]{xcolor}
\usepackage[colorlinks=true, pdfstartview=Fit, linkcolor=blue, citecolor=blue, urlcolor=blue]{hyperref}
\usepackage[normalem]{ulem}

\definecolor{RVgreen}{RGB}{0,116,40}
\newif\ifRVreview
\RVreviewtrue
\ifRVreview\fi

\newsavebox{\RVmathbox}
\makeatletter
\newcommand{\RVmathstrike}[1]{\mathpalette\RVmathstrikeaux{#1}}
\newcommand{\RVmathstrikeaux}[2]{%
	\begingroup\sbox{\RVmathbox}{$\m@th#1#2$}%
	\rlap{\raisebox{.3ex}{\rule{\wd\RVmathbox}{.45pt}}}%
	\usebox{\RVmathbox}\endgroup}
\makeatother

\newsavebox{\RVdisplaybox}
\newcommand{\RVoldmath}[1]{\ifRVreview\begingroup\color{RVgreen}%
	\sbox{\RVdisplaybox}{$\displaystyle\RVmathstrike{#1}$}%
	\[\ifdim\wd\RVdisplaybox>\linewidth\resizebox{\linewidth}{!}{\usebox{\RVdisplaybox}}%
	\else\usebox{\RVdisplaybox}\fi\]\endgroup\fi}

\numberwithin{equation}{section}

\newtheorem{theorem}{Theorem}[section]

\newtheorem{corollary}[theorem]{Corollary}
\newtheorem{proposition}[theorem]{Proposition}
\newtheorem{lemma}[theorem]{Lemma}
\theoremstyle{definition}

\newtheorem{remark}[theorem]{Remark}

\let\originalleft\left
\let\originalright\right
\renewcommand{\left}{\mathopen{}\mathclose\bgroup\originalleft}
\renewcommand{\right}{\aftergroup\egroup\originalright}

\newcommand{\vertiii}{\vert\kern-0.3ex\vert\kern-0.25ex\vert}

\newcommand*{\N}{\ensuremath{\mathbb{N}}}
\newcommand*{\Z}{\ensuremath{\mathbb{Z}}}
\newcommand*{\R}{\ensuremath{\mathbb{R}}}

\newcommand*{\curl}{\ensuremath{\mathrm{curl\,}}}

\newcommand{\f}{\mathbf{f}}

\DeclareSymbolFont{boldoperators}{OT1}{cmr}{bx}{n}
\SetSymbolFont{boldoperators}{bold}{OT1}{cmr}{bx}{n}

\newcommand{\X}{\mathcal{X}}

\DeclareMathOperator*{\osc}{osc}

\newcommand{\e}{\varepsilon}

\makeatletter
\newcommand\avsuminner[2]{%
	{\sbox0{$\m@th#1\sum$}%
		\vphantom{\usebox0}%
		\ooalign{%
			\hidewidth
			\smash{\,\rule[.23em]{8.8pt}{1.1pt} \relax}%
			\hidewidth\cr
			$\m@th#1\sum$\cr
		}%
	}%
}
\makeatother

\makeatletter
\newcommand\avsuminnerr[2]{%
	{\sbox0{$\m@th#1\sum$}%
		\vphantom{\usebox0}%
		\ooalign{%
			\hidewidth
			\smash{\,\rule[.23em]{6pt}{0.7pt} \relax}%
			\hidewidth\cr
			$\m@th#1\sum$\cr
		}%
	}%
}
\makeatother

\def\XXint#1#2#3{{\setbox0=\hbox{$#1{#2#3}{\int}$}
		\vcenter{\hbox{$#2#3$}}\kern-.5\wd0}}

\makeatletter 
\newcommand{\negphantom}{\v@true\h@true\negph@nt} 
\newcommand{\neghphantom}{\v@false\h@true\negph@nt} 
\newcommand{\negph@nt}{\ifmmode\expandafter\mathpalette 
	\expandafter\mathnegph@nt\else\expandafter\makenegph@nt\fi} 
\newcommand{\makenegph@nt}[1]{% 
	\setbox\z@\hbox{\color@begingroup#1\color@endgroup}\finnegph@nt} 
\newcommand{\finnegph@nt}{% 
	\setbox\tw@\null 
	\ifv@ \ht\tw@\ht\z@\dp\tw@\dp\z@\fi \ifh@\wd\tw@-\wd\z@\fi\box\tw@} 
\newcommand{\mathnegph@nt}[2]{% 
	\setbox\z@\hbox{$\m@th #1{#2}$}\finnegph@nt} 
\makeatother

\usepackage{titlesec}

\newcommand{\addperiod}[1]{#1.}
\titleformat{\section}
{\normalfont\Large}{\thesection.}{0.5em}{}
\titleformat*{\subsection}{\normalfont\large}%{\bfseries}
\titleformat{\subsubsection}[runin]
{\bfseries}
{\thesubsubsection.}
{0.5em}
{\addperiod}
\titleformat*{\subsubsection}{\bfseries}
\titleformat*{\paragraph}{\bfseries}
\titleformat*{\subparagraph}{\large\bfseries}

\title{\bf \Large Optimal anisotropic vortex energies for planar circle-valued maps and degenerate limits}

\author{
	Raghavendra Venkatraman
	\thanks{Department of Mathematics, The University of Utah, Salt Lake City, UT.
		{\footnotesize \href{mailto:raghav@math.utah.edu}{raghav@math.utah.edu}.}
	}
}
\date{\today}

\usepackage[nottoc,notlot,notlof]{tocbibind}

\begin{document}
	
	\maketitle
	
	\begin{abstract}
We determine the sharp logarithmic cost of vortices of arbitrary degree for planar~$\mathbb S^1$-valued maps in annular domains, with anisotropic elastic energy. Our calibration argument, based on convex duality, yields estimates uniform in the elastic contrast and reveals cusp singularities in the degenerate limit. As applications, we identify the leading-order energy asymptotics of the anisotropic Ginzburg--Landau problem with negative-degree boundary data in the analysis of~\cite{GMS}, and extend the construction of entire solutions due to~\cite{KLS}, to the case of arbitrary fixed anisotropy. A consequence of our calibration formula is a characterization of the  blow-down limits of these entire solutions, and an anisotropic analogue of the classical Brezis--Merle--Rivi\`ere quantization identity.
	\end{abstract}
	
	\setcounter{tocdepth}{2}  
	\tableofcontents
	\section{Introduction}
	\label{s.intro}
	\subsection{Background and Statement of the main results}
	\label{ss.intro}
	Motivated by questions in continuum models for liquid crystals, in this paper we study the cost of point singularities in planar~$\mathbb{S}^1$-valued maps when the energy is given by an anisotropic variant of the classical harmonic map energy. In particular, the planar Oseen--Frank energy (see~\cite{Virga}) has density of the form
	\begin{equation*}
		a(\mathrm{div}\,u)^2 + b(\mathrm{curl}\,u)^2\,,\qquad a,b>0\,.
	\end{equation*}
	To motivate the problem, let~$\Omega\subset\R^2$ be a smooth, bounded, simply-connected domain and let~$g:\partial\Omega\to\mathbb S^1$ be a given smooth boundary datum. If~$\deg(g)=d\neq0$, then~$g$ does not admit an~$H^1(\Omega;\mathbb S^1)$ extension to~$\Omega$. Relaxing the constraint of~$\mathbb S^1$-valuedness by means of a Ginzburg--Landau penalty, the authors of the celebrated work~\cite{BBH} studied the variational problem
	\begin{equation*}
		\kappa_\e:=\min\Bigl\{\int_\Omega\Bigl(\frac{|\nabla u|^2}2+\frac{(1-|u|^2)^2}{4\e^2}\Bigr)\,dx : u\in H^1(\Omega;\R^2),\ u|_{\partial\Omega}=g\Bigr\}\,.
	\end{equation*}
	In particular, they showed that
	\begin{equation} \label{e.glexp}
		\kappa_\e=\pi|d||\log\e|+O(1)\,,
	\end{equation}
	as~$\e\to0^+$. The logarithmically divergent term in this expansion is accounted for by~$|d|$ vortices of degree~$\mathrm{sgn}(d)$, each carrying an energy of~$\pi|\log\e|$ to leading order. The work~\cite{BBH} and the literature it has inspired give an understanding far beyond this leading-order behavior. Here, our concern is to identify the corresponding vortex cost when~$|\nabla u|^2$ is replaced by the anisotropic energy density above.
	
	\smallskip\noindent A fundamental distinction between the isotropic and anisotropic problems is that vortices of positive and negative degree are no longer energetically equivalent. In particular, a degree-one vortex can be realized by a radial or a tangential vector field, so that all of its elastic distortion is accommodated by the cheaper of the two modes (splay and bend). Such a construction is not available for negative-degree vortices. Indeed, writing an~$\mathbb S^1$-valued map on an annulus in polar coordinates as~$u=e^{i(\theta+\psi)}$, we note that the winding of the relative phase~$\psi$ is~$d-1$. Thus it is degree one, rather than positive degree in general, that is geometrically distinguished. For fixed positive elastic constants, topological considerations still give a logarithmically divergent energy for every nonzero degree. Determining its sharp coefficient is the problem addressed in this paper. We will also see that, even in the limit when one of the two elastic constants vanishes, the logarithmic divergence persists for degrees other than~$0$ and~$1$.
	
	\smallskip\noindent We formulate our problem on annular domains, which provides a natural cell problem for the cost of an isolated defect. An important feature of our estimates is their uniformity with respect to the anisotropy, which permits us to study the limit when one of the two elastic constants vanishes. We also discuss two applications to the anisotropic Ginzburg--Landau problem with negative degree: the identification of the sharp leading-order energy on a bounded domain~\cite{GMS}, and the construction and characterization of entire solutions~\cite{KLS}.
		
	\medskip 
	\noindent We proceed to describe our results precisely. Let~$\rho>0$ be a small parameter, and on the annular domain
	\begin{equation*}
		A_\rho := \{x \in \R^2 : \rho < |x|< 1\}\,,
	\end{equation*}
	we consider the variational problem
	\begin{equation*}
		E_\delta (u; A_\rho) :=  \int_{A_\rho}  (1 + \delta) \bigl( \mathrm{div}\, u\bigr)^2 + (1 - \delta) \bigl(\mathrm{curl}\, u\bigr)^2\,dx \,, 
	\end{equation*}
	defined for~$u \in H^1(A_\rho;\mathbb{S}^1)$. Here~$\delta \in (-1,1)$ is a parameter. The general Frank energy density corresponds, up to the prefactor~$(a+b)/2$, to~$\delta=(a-b)/(a+b)$. By multiplying~$u$ by~$i$, which preserves its degree and interchanges divergence and curl up to sign, it suffices to consider~$\delta\geqslant0$.  Given an integer~$d \in \Z$ our principal goal is to characterize 
	\begin{equation} \label{e.md_def}
		m_d(\rho,\delta) :=  \frac1{|\log \rho|} \inf\{ E_\delta(u,A_\rho): u \in H^1(A_\rho; S^1), \ \deg u = d\}\,,
	\end{equation}
	in the asymptotic limit~$\rho\to0^+$. We study this limit both for fixed~$\delta\in(-1,1)$ and jointly with~$|\delta|\uparrow1$.

\smallskip\noindent To describe the limit, one might first restrict oneself to zero-homogeneous competitors, i.e., maps of the form~$u(r,\theta)=e^{i(\theta+\psi(\theta))}$. After reducing to~$\delta\geqslant0$ as above, the corresponding energy per unit logarithmic length is given by the circle problem
\begin{equation*}
\gamma_d(\delta):=	\min\biggl\{\int_0^{2\pi}a_\delta(\psi)(1+\psi')^2\,d\theta:\ \psi\in H^1(0,2\pi),\ \psi(2\pi)-\psi(0)=2\pi(d-1)\biggr\}\,,
\end{equation*}
where~$a_\delta(t)=1+|\delta|\cos(2t)$. Our first main result is that the minimum of this one-dimensional problem, is precisely the leading-order coefficient of the unrestricted annular problem. In particular, allowing radial dependence cannot lower the energy of a zero-homogeneous minimizer by more than a bounded amount, uniformly both in~$\rho$ and in~$\delta$.
	
	\smallskip \noindent  In order to state our first main theorem, we must introduce some notation. We define, for~$h\geq 0,$ the integrals
	\begin{equation*}
		I_\delta(h) := \int_0^{2\pi} \sqrt{\frac{a_\delta(t)}{a_\delta(t) + h}}\,dt, \quad J_\delta(h) := \int_0^{2\pi} \sqrt{a_\delta(t) (a_\delta(t) +h)}\,dt\,.
	\end{equation*}
	We show in Lemma~\ref{l.calculus} below that, for~$n=|d-1|\geqslant1$, there exists a unique~$h_n(\delta)\geqslant0$ such that
	\begin{equation*}
		I_\delta(h_n(\delta)) = \frac{2\pi}{|d-1|}\,. 
	\end{equation*}
	
	\smallskip \noindent The first main theorem of this paper is 
	\begin{theorem}
		\label{t.min}
		The infimum in~\eqref{e.md_def} is attained. Defining
		\begin{equation}
			\label{e.gammaddef}
			\gamma_d(\delta) := \begin{cases}
				2\pi (1-|\delta|), \quad d =1\\
				4\pi(d-1) + 2|d-1|J_\delta(h_{|d-1|}(\delta)) - 2\pi h_{|d-1|}(\delta), \quad d \neq 1\,
			\end{cases}
		\end{equation}
		there exists a constant~$C_d(\delta)$ that is uniformly bounded in~$\delta$, such that 
		\begin{equation}
			\label{e.gamma_d}
			0 \leqslant \gamma_d(\delta) - m_d(\rho,\delta) \leqslant \frac{C_d(\delta)}{|\log \rho|}\,.
		\end{equation}
		In particular,
		\begin{equation} \label{e.iterated}
			\lim_{\rho\to 0^+}	\sup_{\delta\in (-1,1)} \bigl(\gamma_d(\delta) - m_d(\rho,\delta) \bigr)=0\,. 
		\end{equation}
	\end{theorem}
	\begin{remark}
		\label{e.Cd}
		In the theorem above, the constant~$C_d(\delta)$ satisfies the following estimates for~$d\neq 1$:
		\begin{equation} \label{e.Cdelta_def}
			C_d(\delta) = 2\pi \biggl( 2|\delta| \mathrm{sgn}(d-1) + \int_{1-|\delta|}^{1+|\delta|} \sqrt{1 + \frac{h_{|d-1|}(\delta)}{y}}\,dy\biggr)\,.
		\end{equation}
		Consequently, for any~$d\neq 1$, the constants~$C_d(\delta)$ are uniformly bounded,
		\begin{multline*}
			C_d(\delta)\leqslant4\pi|\delta|\bigl(1+\mathrm{sgn}(d-1)\bigr)
			+4\pi\sqrt{h_{|d-1|}(\delta)}
			\bigl(\sqrt{1+|\delta|}-\sqrt{1-|\delta|}\bigr)
			\\	\leqslant\overline C_d = :=4\pi(1+\mathrm{sgn}(d-1))+4\pi\sqrt{2(|d-1|^2-1)}\,,
		\end{multline*}
		For~$d=1,$ we set~$C_1(\delta)=\overline C_1=0$.
	\end{remark}
	\begin{remark}
		\label{rem:d=0d=1}
		In fact,~$m_0(\rho,\delta)=\gamma_0(\delta)=0$ and~$m_1(\rho,\delta)=\gamma_1(\delta)=2\pi(1-|\delta|)$ for every~$\rho\in(0,1)$. The first assertion follows by testing with a constant map. For the second, the identity~$(\mathrm{div}\,u)^2+(\mathrm{curl}\,u)^2=|\nabla u|^2$ for~$\mathbb S^1$-valued maps, together with the degree constraint on almost every circle and Cauchy--Schwarz, yields
		\begin{equation*}
		E_\delta(u;A_\rho)\geqslant(1-|\delta|)\int_{A_\rho}|\nabla u|^2\,dx
			\geqslant2\pi(1-|\delta|)|\log\rho|\,.
		\end{equation*}
		Equality is attained by the tangential field~$e_\theta$ for~$\delta\geqslant0$ and by the radial field~$e_r$ for~$\delta\leqslant0$.
	\end{remark}
The proof of Theorem~\ref{t.min} proceeds by first studying the one-dimensional variational problem~\eqref{e.1dprob} defining~$\gamma_d(\delta)$. Given a map~$u$ admissible in~\eqref{e.md_def}, a standard lifting lemma (see Appendix~\ref{a.lifting}) gives~$u(r,\theta)=e^{i(\theta+\psi(r,\theta))}$, where the relative phase~$\psi$ is defined on the angular covering of the annulus and satisfies
\begin{equation*}
	\psi(r,\theta+2\pi)-\psi(r,\theta)=2\pi(d-1)\,.
\end{equation*}
Under the change of variables~$s=-\log r$, the energy integrand becomes autonomous in~$(s,\theta)$ and strictly convex in the derivatives of~$\psi$. At the level of the one-dimensional problem, we use convex duality to characterize the minimal cost~$\gamma_d(\delta)$, and show that, for~$d\neq1$, its minimizers satisfy the first-order ODE
\begin{equation} \label{e.ODE-intro}
	\psi_{*,\delta}'=\mathrm{sgn}(d-1)
	\sqrt{1+\frac{h_{|d-1|}(\delta)}{a_\delta(\psi_{*,\delta})}}\,.
\end{equation}
The constant~$h_{|d-1|}(\delta)$, which corresponds to a conserved quantity associated to the one-dimensional variational problem (due to the autonomous character of the integrand), is determined by the prescribed winding of~$\psi_{*,\delta}$. The solution is uniquely determined by its initial phase, and distinct initial phases give translates in~$\theta$ of the relative phase. The autonomy of the two-dimensional integrand (in the Euler coordinates) permits us to recast the convex duality argument in the setting of the full annular problem as a calibration argument. Indeed, the angular term in the calibration is determined by the degree, and the radial term is the difference of the integrals of a bounded primitive on the boundary circles. 

\smallskip \noindent  The upper bound, on the other hand, follows by testing with the zero-homogeneous extension of a circle minimizer. An important feature of our calibration argument is that it also provides a nonnegative quadratic remainder, which quantifies the departure of a competitor from the first-order ODE characterizing the minimizers for~$\gamma_d(\delta)$. As we will see below, this feature proves useful in characterizing the behavior at infinity of entire solutions of the anisotropic Ginzburg--Landau system.

\smallskip\noindent
An observation concerning these minimizers for~$\gamma_d(\delta)$ will be important in an application further below. In the case~$d\leqslant-1$, the~$\pi$-periodicity and evenness of the right-hand side of the ODE~\eqref{e.ODE-intro} imply that the map~$U(\theta)=e^{i(\theta+\psi_{*,\delta}(\theta))}$ satisfies
\begin{equation} \label{e.symmetry-intro}
	U\Bigl(\theta+\frac{\pi}{1-d}\Bigr)
	=-e^{i\frac{\pi}{1-d}}U(\theta)\,,
	\qquad U(-\theta)=\pm\overline{U(\theta)}\,,
\end{equation}
where the reflection condition holds with the choice of normalization~$\psi_{*,\delta}(0)=0$ or~$\pi/2$, respectively. These are precisely the equivariance conditions imposed by the authors of~\cite{KLS} in their construction of entire solutions (see Remark~\ref{r.circleequivariance}).

\smallskip\noindent
Before turning to the degenerate limit, we record two properties of the costs proved in Lemma~\ref{l.properties}. For each~$n\geqslant1$, we have the identity
\begin{equation*}
	\gamma_{1+n}(\delta)-\gamma_{1-n}(\delta)=8\pi n\,,
\end{equation*}
and the function~$\delta\mapsto\gamma_d(\delta)$ is even and concave, and strictly concave for~$d\notin\{0,1,2\}$. The preceding identity quantifies the asymmetry of the vortex costs with respect to the degree, while the concavity property describes their dependence on the elastic contrast.

\smallskip\noindent
Due to the explicit character of~$\gamma_d(\delta)$, we can obtain detailed information in the degenerate limit~$|\delta|\uparrow1$. We undertake this analysis in Section~\ref{s.asymptotic-1d}. The difficulty here is the loss of coercivity of the one-dimensional functional in the natural~$H^1(0,2\pi)$ topology, since~$a_\delta$ vanishes at certain phases in the limit. A change of dependent variable renders the functional uniformly coercive. In this way, we identify the relaxed limiting functional and obtain strong convergence of the transformed minimizers in~$H^1(0,2\pi)$ in Theorem~\ref{t.1dgammaconv}. In the original phase variable, Proposition~\ref{p.charminlim} shows that, for~$|d-1|\geqslant2$, the normalized minimizers converge in~$W^{1,p}(0,2\pi)$ for every~$p\in[1,2)$ to a limiting profile which does not belong to~$H^1(0,2\pi)$. Indeed, setting~$\beta=\frac{\pi}{2|d-1|}$ for~$d\neq1$, the limiting phase normalized by~$\psi_*(0)=0$ is explicitly given by
\begin{equation*}
	\psi_*(\theta)=\mathrm{sgn}(d-1)
	\arcsin\Bigl(\frac{\sin\theta}{\sin\beta}\Bigr)\,,
	\qquad |\theta|\leqslant\beta\,,
\end{equation*}
extended by~$\psi_*(\theta+2\beta)=\psi_*(\theta)+\pi\,\mathrm{sgn}(d-1)$. When~$|d-1|\geqslant2$, the limiting profile has square-root cusp singularities at the angles~$\theta_j=(2j+1)\beta$,~$j\in\Z$. In contrast, the degrees~$0,1,2$ give smooth limiting profiles.

\smallskip\noindent
Our analysis of the degenerate limit concludes in Corollary~\ref{l.expansion}, where we obtain asymptotic expansions for~$h_{|d-1|}(\delta)$ and~$\gamma_d(\delta)$ about~$|\delta|=1$. In particular, writing~$\gamma_d(1)$ for the endpoint value, we have
\begin{equation*}
	\gamma_d(1)=\begin{cases}
		0,&d=1\,,\\
		4\pi d+8|d-1|\cot\dfrac{\pi}{2|d-1|},
		&d\neq1\,.
	\end{cases}
\end{equation*}
A noteworthy consequence is that~$\gamma_{-1}(1)=16-4\pi>0$, in contrast to~$\gamma_1(1)=0$. 

\smallskip\noindent
In the final section of the paper, we provide some applications of Theorem~\ref{t.min} and its proof:
\begin{itemize}
	\item Corollary~\ref{c.modulusofcontinuity} quantifies the convergence of~$m_d(\rho,\delta)$ towards~$\gamma_d(1)$ in the joint limit~$\rho\to0$,~$|\delta|\to1$. Indeed,
	\begin{equation*}
		\bigl|m_d(\rho,\delta)-\gamma_d(1)\bigr|
		\leqslant C(d)\biggl((1-|\delta|)
		\log\frac{e}{1-|\delta|}
		+\frac1{|\log\rho|}\biggr)\,.
	\end{equation*}
	Owing to the uniformity of the calibration lower bound up to~$|\delta|=1$, we can also obtain the sharp logarithmic cost associated to the divergence energy alone (Corollary~\ref{e.divlowerbound}). For instance, every map~$u\in H^1(A_\rho;\mathbb S^1)$ of degree~$-1$ satisfies
	\begin{equation*}
		\int_{A_\rho}(\mathrm{div}\,u)^2\,dx
		\geqslant (8-2\pi)|\log\rho|-C\,,
	\end{equation*}
	and the coefficient of~$|\log\rho|$ is optimal.
	
	\item In Theorem~\ref{t.gms} we identify the leading-order energy in the anisotropic analogue of~\eqref{e.glexp}, for boundary data of degree~$d<0$. In~\cite[Theorems 13.1--13.2]{GMS} the authors prove such an expansion for any fixed~$|\delta|<1$, in which the leading-order coefficient is expressed as a minimum over partitions of the degree. Their identification of the optimal partition into degree~$-1$ vortices is limited to the regime~$|\delta|\leqslant\frac2{|d|+2}$. Our contribution here is to identify the cost of each degree and thereby the optimal partition for arbitrary fixed~$|\delta|<1$. To this end, we make use of a structural property of the costs~$\gamma_d(\delta)$, established in Lemma~\ref{l.properties}, which we believe is of independent interest: for fixed~$\delta$, the sequence~$d\mapsto\gamma_d(\delta)$ is strictly convex, and in particular
	\begin{equation*}
		\gamma_{r+s}(\delta)>
		\gamma_r(\delta)+\gamma_s(\delta)
		\qquad\mbox{if }r,s\neq0
		\mbox{ have the same sign}.
	\end{equation*}
	Consequently, the optimal cost associated to a partition of a nonzero total degree~$d$ is obtained by splitting into~$|d|$ vortices of degree~$\mathrm{sgn}(d)$. In conjunction with the results of~\cite{GMS}, this yields
	\begin{equation*}
		\min_{u|_{\partial\Omega}=g} E_{\e,\delta}(u)
		=\frac{|d|}{2}\gamma_{-1}(\delta)|\log\e|
		+o(|\log\e|)\,,
		\qquad d=\deg(g)<0\,,
	\end{equation*}
	where~$E_{\e,\delta}$ denotes the anisotropic Ginzburg--Landau energy.
	
	\item Our final application, discussed in Theorem~\ref{t.entire}, is to the construction of entire solutions of the Euler--Lagrange system
	\begin{equation}\label{e.GLsystem-intro}
		\begin{cases}
			\Delta u+\delta\nabla(\mathrm{div}\,u)
			+\delta\curl^*(\curl u)
			=(|u|^2-1)u &\quad\mbox{in }\R^2,\\
			|u(x)|\to1 &\quad\mbox{as }|x|\to\infty,\\
			\deg(u;\partial B_r)=d<0
			&\quad\mbox{for all }r\gg1\,,
		\end{cases}
	\end{equation}
	where~$\curl^*\xi=(\partial_2\xi,-\partial_1\xi)$. The authors of~\cite{KLS} constructed such solutions for~$|\delta|<\delta_0(d)$ through an elegant symmetry-based minimization procedure. In more detail, they minimized the anisotropic Ginzburg--Landau energy on increasingly larger balls in the equivariance classes corresponding to~\eqref{e.symmetry-intro}. A compactness argument provides a solution to the PDE, but one must still identify its degree at infinity. Equivariance imposes the restriction that this degree~$D$ belongs to~$d+2(1-d)\Z$. In~\cite{KLS}, a careful energy comparison gives~$D=d$ for small~$|\delta|$. Our approach differs from theirs at precisely this step: we adapt the calibration lower bound to maps that are not exactly~$\mathbb S^1$-valued and, using the structural properties of~$\gamma_d(\delta)$, obtain the desired degree for every~$|\delta|<1$.
	
	\smallskip\noindent
	In fact, our calibration argument permits us to go beyond the construction of these entire solutions and characterize their behavior at infinity. More precisely, in each of the two equivariance classes one obtains an entire solution~$u$ of~\eqref{e.GLsystem-intro} which locally minimizes the energy~$\mathcal E_\delta$ defined in~\eqref{e.GLenergy} with respect to equivariant perturbations and satisfies
	\begin{equation*}
		\mathcal E_\delta(u;B_R)
		=\frac12\gamma_d(\delta)\log R
		+O_{\delta,d}(1)\,,
		\qquad R\to\infty\,.
	\end{equation*}
	The importance of retaining the quadratic remainder in our calibration lower bound becomes apparent at this stage. Indeed, the preceding energy expansion, combined with the calibration lower bound, implies the integrability of this quadratic remainder on the semi-infinite cylinder obtained by making the change of variables~$s=-\log r$ outside a sufficiently large ball. Thus, asymptotically, the angular dependence of the entire solution is governed by the first-order ODE characterizing the minimizers for~$\gamma_d(\delta)$, while its radial dependence vanishes in logarithmic coordinates. Exploiting the reflection symmetry to fix the phase of the limiting profile, we obtain
	\begin{equation*}
		u(R\,\cdot)\longrightarrow U_{\delta,d}
		\qquad\mbox{strongly in }
		H^1_{\rm loc}(\R^2\setminus\{0\};\R^2)\,,
	\end{equation*}
	where~$U_{\delta,d}$ is the homogeneous extension of the corresponding equivariant circle minimizer.
	
	\smallskip\noindent
	The quantitative control afforded by the quadratic remainder also permits us to pass to the limit in the Pohozaev identity along a suitable sequence of radii. In this way, we obtain an anisotropic analogue of the classical quantization identity of Brezis--Merle--Rivi\`ere~\cite{BMR} for the potential energy of entire solutions of the Ginzburg--Landau system. Namely,
	\begin{equation*}
		\int_{\R^2}W(u)\,dx
		=\frac14\int_{\R^2}(1-|u|^2)^2\,dx
		=\frac14\gamma_d(\delta)\,.
	\end{equation*}
	In the isotropic case~$\delta=0$, recalling that~$\gamma_d(0)=2\pi d^2$, we recover the classical quantization identity
	\begin{equation*}
		\int_{\R^2}(1-|u|^2)^2\,dx=2\pi d^2\,.
	\end{equation*}
\end{itemize}

\subsection{Review of related literature}
\label{ss.lit}

As mentioned in the introduction, the celebrated work~\cite{BBH} developed energy estimates for~$\mathbb S^1$-valued maps on perforated domains, and used this analysis to study the asymptotics of the Ginzburg--Landau energy. This work has inspired a number of important works, and a survey of that literature is beyond the scope of our work. Instead, we mainly review works most closely related to \emph{anisotropic} variants of the Ginzburg--Landau energy or the planar harmonic map problem on perforated domains considered here.

Motivated by smectic liquid crystals, the authors of~\cite{CKP} analyze the asymptotics of an anisotropic Ginzburg--Landau energy with unequal fixed positive coefficients on divergence (splay) and curl (bend), in a smooth bounded domain with positive-degree Dirichlet data. They identify the leading-order cost in terms of degree-one defects and derive a renormalized energy governing their locations. The relative simplicity of the leading-order positive-degree problem is related to Remark~\ref{rem:d=0d=1}: a degree-one vortex can be either divergence-free or curl-free. In contrast, the analogous identification of the leading-order coefficient for negative-degree Dirichlet data requires a sharp lower bound for the energy of vortices of negative degree.

Another line of work, motivated by phase transitions in liquid crystals, concerns elastic energies with increasingly disparate coefficients for divergence and curl; see~\cite{GSV,GNSV,GNSV2}. In particular, the authors of~\cite{GNSV,GNSV2} obtain lower bounds on the divergence energy of an~$H^1(A_\rho;\mathbb S^1)$ map of prescribed degree. In the degree~$-1$ case, the corrected bound in~\cite{GNSV2} depends on a further quantity associated to the map. Theorem~\ref{t.min}, through Corollary~\ref{e.divlowerbound}, identifies the optimal logarithmic lower bound depending only on the degree, including in the degree~$-1$ case.

The works~\cite{GMS,KLS} address the fixed-anisotropy problem in the case of negative degree, at the level of the asymptotic energy in bounded domains and the construction of entire solutions, respectively. The preceding discussion describes how our sharp annular lower bounds allow us to dispense with the small-anisotropy assumptions in some of their results. 

Finally, the authors of~\cite{BGLV} study the loss of coercivity of the energy
\begin{equation*}
	\int_\Omega(\mathrm{div}\,u)^2
	+\e(\mathrm{curl}\,u)^2\,dx
\end{equation*}
among~$\mathbb S^1$-valued maps as~$\e\to0$. In the regime of uniformly bounded energy, they establish compensated fractional regularity and compactness, together with results on the preservation of degree and compactness of boundary traces. 
	
\section*{Declaration on collaboration with AI}
The results of this paper were obtained, in part, with the help of ChatGPT model 6.0. I worked out the convexity proof of Theorem~\ref{t.min} in summer 2025. I began writing this paper in October 2026, at which point I used AI to check my computations and streamline my arguments. The results on asymptotic analysis as~$|\delta|\to 1$ discussed in Section~\ref{s.asymptotic-1d} and associated computations were largely carried out by ChatGPT, whose work I checked, digested, and rewrote. Finally, in Section~\ref{s.conseq}, I used ChatGPT to help me digest the papers~\cite{GMS,KLS}. I was then able to remove the restrictions on the size of~$|\delta$ in these papers by replacing their lower bound steps by the sharp calibration lower bound in Theorem~\ref{t.min}.  Finally, I used AI to check the entire document for correctness, and copy-edits. 

This manuscript has no AI generated content, and all its results were digested and written by me.  I take full responsibility of its contents. 
\section*{Acknowledgements}
My work was supported by a grant from the National Science Foundation NSF DMS-2407592. 

	\section{Proof of the main result}
	\label{s.proof}
	The proof of Theorem~\ref{t.min} is organized in a number of steps. In our first step, we rewrite the energy in ``Euler coordinates'' which is convenient for the subsequent convex duality argument, since it gives rise to an autonomous integrand. 
	
	Let~$u \in H^1(A_\rho,S^1)$ be fixed throughout this section, with degree~$d.$  Our goal is to get upper and lower bounds on~$E_\delta(u;A_\rho).$ We will assume that~$d\neq 1,$ since the~$d=1$ case admits an elementary treatment recalled in Remark~\ref{rem:d=0d=1}. Thus, we introduce 
	\begin{equation} \label{e.knsigma}
		k := d-1, \quad n := |k|, \quad \quad \sigma := \mathrm{sgn}(k) \,,
	\end{equation}
	so that~$k = \sigma n$.  We introduce the change of variables~$r = e^{-s} \iff s = -\log r,$ and the associated transformation~$F : C_{|\log \rho|} \to A_\rho$ via 
	\begin{equation*}
		F(s,\theta) := e^{-s}(\cos \theta, \sin \theta)\,, \quad (s,\theta) \in C_{|\log \rho|} := \bigl(0, |\log \rho|\bigr)\times  \R/ (2\pi \Z) \,.
	\end{equation*}
	The basic lifting lemma that is at the heart of our estimates is 
	\begin{lemma}
		\label{l.lifting}
		There exists~$\eta \in H^1(C_{|\log\rho|};\R)$ such that 
		\begin{equation*}
			u(F(s,\theta)) = e^{i(\theta + \psi(s,\theta))}, \quad \psi(s,\theta) := (d-1)\theta + \eta(s,\theta). 
		\end{equation*}
		In particular,~$\eta$ is~$2\pi-$periodic whereas~$\psi$ satisfies~$\psi(s,\theta+2\pi) - \psi(s,\theta) = 2\pi (d-1)$. 
	\end{lemma}
	\begin{proof}
		The standard proof of Lemma~\ref{l.lifting} is postponed to Appendix~\ref{a.lifting}. 
	\end{proof}
	Towards obtaining the scaling of~$m_d(\rho,\delta)$ with respect to~$\rho,$ let us make some basic observations. As~$\mathrm{div}\, (u^\perp) = - \mathrm{curl}\, u, $ and~$\mathrm{curl}\, (u^\perp) = \mathrm{div}\, u$ we have~$E_{-\delta} (u^\perp) = E_\delta (u).$ Therefore, in what follows we may assume~$\delta\geqslant0,$ since~$m_d(\rho,\delta)$ only depends on~$|\delta|.$ 
	\noindent Now, for~$\delta \in [0,1)$ we introduce the periodic functions 
	\begin{equation*}
		a_\delta(t) := 1 + \delta \cos (2t), \quad b_\delta (t) := \delta \sin (2t), \quad c_\delta (t) = 1 - \delta \cos (2t)\,.
	\end{equation*}
	We have 
	\begin{lemma}
		\label{l.energyrep}
		The energy~$E_\delta$ rewrites as 
		\begin{equation} \label{e.energystheta}
			E_\delta (u;A_\rho) = \int_{(0,|\log \rho|) \times (0,2\pi)} \bigl\{ c_\delta(\psi) \psi_s^2 + 2b_\delta(\psi) \psi_s (1 + \psi_\theta) + a_\delta(\psi) (1 + \psi_\theta)^2\bigr\}\,ds\,d\theta\,. 
		\end{equation}
	\end{lemma}
	\begin{proof}
		As usual, we let~$e_r(\theta) := (\cos\theta,\sin \theta)$ and~$e_\theta := (-\sin \theta,\cos \theta)$ denote the unit vectors in the radial and ``circular tangent'' directions respectively. Then, evidently, a direct computation entails 
		\begin{multline*}
			F_s = -r e_r, \quad F_\theta = r e_\theta, \quad |\det DF| = |F_s \times F_\theta| = r^2 = e^{-2s} \\
			\implies \,d x =r\,|dr|\,d\theta =  r^2 \,ds\,d\theta = e^{-2s}\,ds\,d\theta\,. 
		\end{multline*}
		Also, by the chain rule, we know 
		\begin{equation*}
			U(s,\theta) = u(F(s,\theta)) \implies U_s = -r Du (F(s,\theta)) e_r, \quad U_\theta = r Du(F(s,\theta)) e_\theta\,, 
		\end{equation*}
		so that~$|\nabla u(F(s,\theta))|^2 = \frac1{r^2}\bigl( |U_s|^2 + |U_\theta|^2\bigr)$, and by the change of variables formula,
		\[\int_{A_\rho} |\nabla u|^2 \,dx =  \int_{(0,|\log \rho|) \times (0,2\pi)} \bigl( |U_s|^2 + |U_\theta|^2\bigr)\,ds\,d\theta\,. \]
		This is the desired representation in the isotropic case~$\delta=0$, and is a manifestation of the conformal invariance of the Dirichlet energy in two dimensions.  We turn to the general case when~$\delta \neq 0.$ Recalling that~$ u (s,\theta) = e^{i (\theta + \psi(s,\theta))},$ we obtain that 
		\begin{equation*}
			u = (\cos \psi) e_r + (\sin \psi) e_\theta\,.
		\end{equation*}
		Here and in what follows, we go back and forth between the familiar polar coordinates~$(r,\theta)$ and the Euler coordinates~$(s,\theta)$, with the understanding that the function~$\psi$ is always evaluated at~$s=-\log r.$ 
		First, since 
		\begin{equation*}
			\mathrm{div}\, u = \frac1{r} \partial_r (r (u \cdot e_r)) + \frac1{r} \partial_\theta \bigl( u \cdot e_\theta\bigr)\,,
		\end{equation*}
		we compute~$\partial_r \bigl( r \cos \psi) = \cos \psi  - r \sin \psi \partial_r \psi  = \cos \psi + \sin \psi \partial_s \psi, $ and~$ \partial_\theta(\sin \psi) = \cos \psi \partial_\theta \psi.$ It follows that 
		\begin{equation} \label{e.rdivu}
			r \mathrm{div }\, u = \sin \psi \psi_s + (1 + \psi_\theta)\cos \psi\,. 
		\end{equation}
		Similarly, as
		\[\mathrm{curl}\, u = \frac1{r} \partial_r (r (u \cdot e_\theta )) - \frac1{r} \partial_\theta (u\cdot e_r)\,,\]
		we obtain~$\partial_r (r \sin \psi) = \sin \psi + r \cos \psi \partial_r \psi = \sin \psi - \cos \psi \partial_s\psi$  and~$\partial_\theta (\cos \psi) = -\sin \psi \partial_\theta \psi$, which assemble to yield 
		\begin{equation}
			\label{e.rcurlu}
			r\mathrm{curl}\, u = -\cos\psi \partial_s \psi + \sin \psi(1+\partial_\theta\psi)\,. 
		\end{equation}
		Therefore, using the change of variables formula, we compute 
		\begin{multline} \label{e.energy-euler}
			E_\delta(u) 
			= \int_{(0,|\log \rho|) \times (0,2\pi)} (1+\delta) \bigl( \sin \psi  \partial_s \psi + \cos \psi (1 + \partial_\theta \psi)\bigr)^2 \\ + (1 - \delta) \bigl( - \cos \psi \partial_s \psi + \sin \psi (1 + \partial_\theta \psi)\bigr)^2 \,ds\,d\theta 
		\end{multline}
		Expanding the squares and collecting like terms, the coefficient of~$(\partial_s \psi)^2$ is
		\begin{equation*}
			(1 + \delta) \sin^2 \psi + (1-\delta) \cos^2 \psi = 1 - \delta \cos (2\psi) = c_\delta(\psi)\,,
		\end{equation*}
		that of~$(1+\partial_\theta \psi)^2$ is 
		\begin{equation*}
			(1+\delta) \cos^2 \psi + (1-\delta) \sin^2 \psi = 1 + \delta \cos(2\psi) = a_\delta(\psi)\,,
		\end{equation*}
		and finally, the cross term is 
		\begin{equation*}
			4 \delta \sin \psi \cos \psi \partial_s \psi (1 + \partial_\theta \psi) = 2 \delta \sin (2\psi) \partial_s \psi (1 + \partial_\theta \psi)  = 2 b_\delta (\psi) \partial_s \psi (1 + \partial_\theta \psi)\,. 
		\end{equation*}
		The lemma is therefore proved. 
	\end{proof}
	\begin{remark}
		\label{r.matrixrep}
		As quadratic forms, it is clear that the right hand side is equivalent to 
		\begin{equation*}
			E_\delta (u;A_\rho) = \int_{(0,|\log \rho|) \times (0,2\pi)} \begin{pmatrix}
				\partial_s\psi & 1 + \partial_\theta \psi 
			\end{pmatrix} \begin{pmatrix}
				c_\delta (\psi) & b_\delta(\psi)\\
				b_\delta(\psi) & a_\delta(\psi)
			\end{pmatrix}\begin{pmatrix}
				\partial_s\psi\\
				1 + \partial_\theta \psi
			\end{pmatrix}\,ds\,d\theta\,.
		\end{equation*}
		The associated matrix 
		\begin{equation*}
			M_\delta(t) := \begin{pmatrix}
				c_\delta(t) & b_\delta(t)\\
				b_\delta(t) & a_\delta(t)
			\end{pmatrix}\,,
		\end{equation*}
		admits the spectral decomposition 
		\begin{equation*}
			M_\delta(t) = \begin{pmatrix}
				\sin t & - \cos t\\
				\cos t & \sin t
			\end{pmatrix} \begin{pmatrix}
				1 + \delta & 0 \\
				0 & 1 - \delta
			\end{pmatrix} \begin{pmatrix}
				\sin t &  \cos t\\
				-\cos t & \sin t
			\end{pmatrix}\,. 
		\end{equation*} 
		In particular, by the~$\delta=0$ computation from the proof of Lemma~\ref{l.energyrep} we obtain the bounds 
		\begin{equation*}
			(1 - |\delta|) \int_{A_\rho} |\nabla u|^2 \leqslant E_\delta(u) \leqslant (1 + |\delta|) \int_{A_\rho} |\nabla u|^2\,dx\,. 
		\end{equation*}
		We know from classical Ginzburg-Landau theory that for a degree~$d$ map~$u$, the Dirichlet energy~$\int_{A_\rho} |\nabla u|^2 $ has energy that scales (at least) like~$|\log \rho|$. 
	\end{remark}
	\subsection{Analysis of an auxiliary one-dimensional variational problem}
	\label{s.1dproblem} 
	The goal of this section is to obtain a complete characterization of minimizers of a one-dimensional variational problem obtained by looking for functions that only depend on~$\theta$. Once we have a complete and explicit understanding of these minimizers, we can obtain sharp two-sided bounds for the minimum energy of the full problem in~\eqref{e.md_def}. 
	Towards this goal, recalling that~$m_d(\rho,\delta)$ only depends on~$|\delta|,$ we continue assuming that~$\delta \in [0,1)$ and study the one-dimensional variational problem
	\begin{equation}\label{e.1dprob}
		\gamma_d(\delta) := \min\biggl\{ \int_0^{2\pi} a_\delta(\psi(\theta))(1+\psi'(\theta))^2\,d\theta: \psi \in H^1(0,2\pi) : \psi(2\pi)-\psi(0)= 2\pi (d-1)\biggr\}\,. 
	\end{equation}
	It is a straightforward consequence of the direct method of the calculus of variations that~\eqref{e.1dprob} has a minimizer for every~$\delta\in [0,1).$ We first derive an intermediate lower bound that relies on convex analysis. Recall from~\eqref{e.knsigma} that~$k=d-1, \sigma = \mathrm{sgn}(k),$ and that by choice,~$d\neq1$ (see Remark~\ref{rem:d=0d=1}).
	\begin{lemma}
		\label{l.intermediatebound}
		We have
		\begin{equation} \label{e.gammadlb}
			\gamma_d(\delta) \geqslant 4\pi k + \sup_{h\geq 0} \biggl\{ 2|k|\int_0^{2\pi} \sqrt{a_\delta(t) \bigl( a_\delta(t) + h\bigr)}\,dt - 2\pi h \biggr\}\,.
		\end{equation}
	\end{lemma}
	
	\begin{proof}
		We analyze the properties of the minimizers and the minimum energy, by exploiting the fact that the Lagrangian
		\begin{equation} \label{e.convex}
			L(t,v) := a_\delta(t) (1+v)^2 \mbox{ is convex in its dependence on } v\,. 
		\end{equation}

		\noindent Let us record some preliminary observations that rely on~\eqref{e.convex}. The Legendre transform with respect to~$v$ is given by
		\begin{equation}
			L^*(t,\xi) := \sup_v \bigl\{ \xi v - L(t,v) \bigr\} = \frac{\xi^2}{4a_\delta(t)} - \xi\,. 
		\end{equation}
		For each~$h\geqslant0$, we let~$Q_h(t)$ solve
		\begin{equation*}
			L^*(t,Q_h(t)) = h\,.
		\end{equation*}
		This is a quadratic equation that can be explicitly solved. We make the choice of the root corresponding to the direction of winding:
		\begin{equation} \label{e.Qh}
			Q_h(t) = 2a_\delta(t) + 2\sigma \sqrt{a_\delta(t) \bigl( a_\delta(t) +h\bigr)}\,,
		\end{equation}
		where, we recall from~\eqref{e.knsigma} that~$\sigma = \mathrm{sgn}(d-1),$ and the reason for this choice will become apparent in due course. The associated slope of the Legendre dual is 
		\begin{equation} \label{e.fdef}
			f_h(t) = \partial_\xi L^*(t,Q_h(t)) = \sigma \sqrt{\frac{a_\delta(t) + h}{a_\delta(t)}}\,. 
		\end{equation}
		Using that~$(L^*)^* = L,$ we know that 
		\begin{equation} \label{e.legdual}
			L(t,v) = \sup_\xi \bigl\{ \xi v - L^*(t,\xi)\bigr\} \geqslant Q_h(t)v - h\,. 
		\end{equation}
		In fact, completing squares, we know that the difference of the two sides is 
		\begin{equation}\label{e.completesq}
			L(t,v) -\bigl( Q_h(t)v - h\bigr) = a_\delta(t) \bigl( v - f_h(t)\bigr)^2\,. 
		\end{equation}
		Now, for each~$\psi$ admissible in~\eqref{e.1dprob} the change of variables formula and the periodicity of~$t\mapsto a_\delta(t)$ yield  
		\begin{equation*}
			\int_0^{2\pi} Q_h(\psi(\theta))\psi'(\theta)\,d\theta = k \int_0^{2\pi} Q_h(t)\,dt\,;
		\end{equation*}
		recall once again from~\eqref{e.knsigma} that~$k=d-1 \neq 0$ by assumption.
		Thus, plugging in~$t = \psi(\theta), v=\psi'(\theta)$ in the pointwise identity~\eqref{e.legdual} and integrating on~$\theta \in [0,2\pi]$ we obtain the lower bound 
		\begin{equation*}
			\int_0^{2\pi} a_\delta(\psi(\theta)) \bigl(1 + \psi'(\theta)\bigr)^2 \,d\theta \geqslant \int_0^{2\pi} Q_h(\psi(\theta))\psi'(\theta)\,d\theta - 2\pi h = k \int_0^{2\pi} Q_h(t)\,dt  - 2\pi h\,. 
		\end{equation*}
		To continue, observe that 
		% RV layout only: wrap the existing display.
		\begin{multline*}
			k	\int_0^{2\pi} Q_h(t)\,dt = k \int_0^{2\pi} 2 a_\delta(t) + 2\sigma \sqrt{a_\delta(t)\bigl( a_\delta(t) + h\bigr)} \,dt \\
			= 4\pi k + 2k\sigma \int_0^{2\pi} \sqrt{a_\delta(t) \bigl( a_\delta(t) + h\bigr)}\,dt
		\end{multline*}
		The choice of the sign in~\eqref{e.Qh} is now clear: we chose the sign~$\sigma = \mathrm{sgn}(k)$ in order to get the better lower bound from the product~$k \sigma = k \mathrm{sgn}(k) = |k|.$ Inserting this in the previous display,  we obtain the lower bound
		\begin{equation*}
			\int_0^{2\pi} a_\delta(\psi(\theta)) \bigl( 1 + \psi'(\theta)\bigr)^2 \,d\theta \geqslant 4\pi k + 2|k| \int_0^{2\pi} \sqrt{a_\delta(t)\bigl( a_\delta (t)+ h\bigr)} \,dt - 2\pi h\,. 
		\end{equation*}
		As~$h>0$ is arbitrary, taking supremum over~$h$  completes the proof of the lemma. 
	\end{proof}
	
	\noindent In the next lemma, we proceed to optimize over~$h.$ For convenience, let us set
	\begin{equation*}
		F(h) := 2|k| \int_0^{2\pi} \sqrt{a_\delta(t) (a_\delta(t) + h)} \,dt - 2\pi h\, \quad h \geq 0\,.
	\end{equation*}
	The next lemma records properties of~$F : \R_+ \to \R$.
	\begin{lemma} \label{l.calculus}
		The maximizer of the function~$F$ is unique. Denoting it by~$h_n(\delta)$, where~$n=|k|$, it satisfies 
		\begin{equation} \label{e.hkdef}
			\int_0^{2\pi} \sqrt{\frac{a_\delta(t)}{a_\delta(t) + h_n}} \,dt = \frac{2\pi}{|k|}\,.
		\end{equation}
		The number~$h_n(\delta)$ satisfies 
		\begin{equation*}
			(1-|\delta|)((d-1)^2-1)\leqslant h_n(\delta) \leqslant (d-1)^2-1\,. 
		\end{equation*}
	\end{lemma}
	\begin{proof}
		Differentiating under the integral sign, we find
		\[
		F'(h)=|k|I_\delta(h)-2\pi,\qquad
		F''(h)=-\frac{|k|}{2}\int_0^{2\pi}
		\frac{\sqrt{a_\delta(t)}}{(a_\delta(t)+h)^{3/2}}\,dt<0.
		\]
		Since~$F'(0)=2\pi(|k|-1)$ and~$F'(h)\to-2\pi$ as~$h\to\infty$, the strictly concave function~$F$ has a unique maximizer~$h_n(\delta)$, where~$n=|k|$. If~$n=1,$ then~$h_1=0$; otherwise~$h_n>0$ and~$F'(h_n)=0$. In either case,~\eqref{e.hkdef} follows. For the lower bound, by~$a_\delta\geqslant1-|\delta|$,
		\[
		\frac1n=\frac{I_\delta(h_n)}{2\pi}
		\geqslant\sqrt{\frac{1-|\delta|}{1-|\delta|+h_n}}.
		\]
		For the upper bound, Jensen's inequality for the concave function~$a\mapsto\sqrt{a/(a+h_n)}$ (and~$(2\pi)^{-1}\int_0^{2\pi}a_\delta=1$) yields
		\[
		\frac1n\leqslant\frac1{\sqrt{1+h_n}}.
		\]
		Rearranging gives the desired two-sided bounds.
	\end{proof}
	\noindent Combining the preceding two lemmas, we obtain 
	\begin{corollary}
		\label{c.lowerbound--part1}
		For any~$d\neq 1$ setting~$k= d-1$, we have 
		\begin{equation*}
			\gamma_d(\delta) \geqslant 4\pi k + 2|k| \int_0^{2\pi} \sqrt{a_\delta(t) \bigl( a_\delta(t) + h_n\bigr)}\,dt - 2\pi h_n \,.
		\end{equation*}
	\end{corollary}
	\noindent We next show that, thanks to~\eqref{e.completesq}, this inequality is actually achieved by a specific profile; this is a manifestation of the fact that the lower bound from convex duality is sharp for the variational problem defining~$\gamma_d(\delta).$ 
	Precisely, we have 
	\begin{proposition}
		\label{e.equality}
		For any~$d \neq 1$ and~$\delta \in (-1,1)$ we have,
		\begin{equation}
			\gamma_d(\delta) = 4\pi (d-1) + 2|d-1|\int_0^{2\pi} \sqrt{a_\delta(t)\bigl(a_\delta(t)+h_n\bigr)}\,dt - 2\pi h_n\,. 
		\end{equation}
		
	\end{proposition}
	\begin{proof}
	We define~$h_n\geqslant0$ via~\eqref{e.hkdef},
	where~$n=|d-1|$, and set
		\begin{equation*} 
			f_{h_n}(t) := \sigma \sqrt{\frac{a_\delta(t) + h_n}{a_\delta(t)}}\,,  \mbox{ where } \quad \sigma = \mathrm{sgn}\,(k)  = \mathrm{sgn} (d-1)\,.
		\end{equation*}
		This function is well-defined as~$a_\delta(t) \geqslant 1 - |\delta| > 0$, and is smooth and~$\pi$-periodic satisfying
		\begin{equation*}
			1 \leqslant	|f_{h_n}(t)| \leqslant  \sqrt{1+ \frac{h_n}{1-|\delta|}}\,, \quad \mathrm{sgn}\, f_{h_n}=\sigma\,. 
		\end{equation*}
		We look for a profile making the nonnegative square in~\eqref{e.completesq} vanish pointwise. Once the winding condition is verified, such a profile is a minimizer, and every minimizer satisfies the same first-order ODE by~\eqref{e.completesq}:
		\begin{equation}\label{e.psidef}
			\begin{cases}
				\psi'(\theta) = f_{h_n}(\psi) &\quad 0 \leqslant \theta \leqslant 2\pi\\
				\psi(2\pi) - \psi(0) = 2\pi (d-1)\,.& 
			\end{cases}
		\end{equation}
		As the sign of~$f$ does not change, the phase~$\psi$ moves monotonically. The constant~$h_n$ is the value of the conserved Hamiltonian~$a_\delta(\psi)((\psi')^2-1)$, determined by the winding constraint. To verify this constraint, we solve~\eqref{e.psidef} explicitly:
		\begin{equation*}
			\Xi(t) := \int_0^t \frac{\,dz}{|f_{h_n}(z)|} = \int_0^t \sqrt{\frac{a_\delta(z)}{a_\delta(z) + h_n}}\,dz \,.
		\end{equation*}
		Consequently,~$\Xi: \R \to \R$ is smooth and strictly increasing. By the fundamental theorem of calculus
		\begin{equation*}
			\frac{\,d}{\,d\theta} \Xi( \psi(\theta)) = \frac{\psi'(\theta)}{|f_{h_n}(\psi(\theta))|} = \sigma\,, 
		\end{equation*} 
		and so,
		\begin{equation*}
			\psi(\theta) = \Xi^{-1} \bigl( \Xi(\psi(0)) + \sigma \theta\bigr)\,. 
		\end{equation*}
		Moreover, by the~$2\pi-$periodicity of~$f,$ we know 
		\begin{equation*}
			\Xi(t + 2\pi) = \int_0^{t+2\pi} \frac{\,dz}{|f_{h_n}(z)|} = \int_0^{t} \frac{\,dz}{|f_{h_n}(z)|} + \int_t^{t + 2\pi} \frac{\,dz}{|f_{h_n}(z)|}  = \Xi(t) + \frac{2\pi}{|k|}\,,
		\end{equation*}
		which can be iterated to yield~$\Xi(t+2\pi k) = \Xi(t) + 2\pi \sigma.$ Injectivity of~$\Xi$ then entails that~$\psi(2\pi)=\psi(0)+2\pi k.$
		Therefore, the function~$\psi$ defined via~\eqref{e.psidef} is admissible for the variational problem~\eqref{e.1dprob}. Plugging in~$t=\psi(\theta), v=\psi'(\theta)$ in the pointwise identity~\eqref{e.completesq} and integrating on~$[0,2\pi]$ therefore yields
		\begin{align*}
			\int_0^{2\pi} L(\psi(\theta),\psi'(\theta)) \,d\theta &= \int_0^{2\pi} Q_{h_n}(\psi(\theta))\psi'(\theta) \,d\theta - 2\pi h_n \\ &\qquad + \int_0^{2\pi} a_\delta(\psi(\theta))\bigl( \psi'(\theta) - f_{h_n}(\psi(\theta))\bigr)^2\,d\theta\\
			&= 4\pi k + 2k\sigma \int_0^{2\pi} \sqrt{a_\delta(t)(a_\delta(t)+h_n)}\,dt - 2\pi h_n
		\end{align*}
		where the last term of the first  line vanishes using~\eqref{e.psidef}. The lower bound from Corollary~\ref{c.lowerbound--part1} completes the proof of the proposition, since we have constructed a competitor which achieves that lower bound. 
		Conversely, equality of the energy with the lower bound forces the square in~\eqref{e.completesq} to vanish almost everywhere, so every minimizing lifting satisfies~\eqref{e.psidef}.
	\end{proof}
	\begin{remark}[Equivariance] 
		\label{r.circleequivariance} 
		For~$d\leqslant-1,$ setting~$n=1-d,$ we note
		that the minimizers~$U(\theta)=e^{i(\theta+\psi(\theta))}$
		of the circle problem automatically satisfy
		the rotational equivariance condition
		\begin{equation}\label{e.circlerotation}
			U\biggl(\theta+\frac{\pi}{n}\biggr)
			=-e^{i\pi/n}U(\theta).
		\end{equation}
		Indeed, since~$\psi'=f(\psi),$ where~$f$ is
		negative and~$\pi$-periodic, and since
		\begin{equation*}
			\int_0^\pi\frac{dt}{|f(t)|}=\frac{\pi}{n},
		\end{equation*}
		a usual periodicity argument implies
		\begin{equation*}
			\psi\biggl(\theta+\frac{\pi}{n}\biggr)
			=\psi(\theta)-\pi,
		\end{equation*}
		from which~\eqref{e.circlerotation} follows.
		
		\noindent	Furthermore, since~$f$ is even and~$\pi$-periodic,
		uniqueness for the ODE~$\psi'=f(\psi)$ implies
		that the solutions normalized by~$\psi(0)=0$
		and~$\psi(0)=\pi/2$ satisfy, respectively,
		\begin{equation*}
			\psi(-\theta)=-\psi(\theta)
			\quad\mbox{and}\quad
			\psi(-\theta)=\pi-\psi(\theta).
		\end{equation*}
		Thus, upon suitably normalizing the phase,
		we obtain minimizers satisfying either of
		the reflection equivariance conditions
		\begin{equation}\label{e.circlereflection}
			U(-\theta)=\pm\overline{U(\theta)}.
		\end{equation}
		We point out that~\eqref{e.circlerotation}
		and~\eqref{e.circlereflection} are precisely
		the equivariance conditions imposed by
		the authors of~\cite{KLS}
		in their construction of entire solutions of
		the anisotropic Ginzburg-Landau system.
		Our results in Theorem~\ref{t.min} contribute towards the understanding obtained by those authors, and we describe this in Section~\ref{s.conseq}.
	\end{remark}
	
	\subsection{Proof of Theorem~\ref{t.min} by a calibration argument}\label{ss.annular}
	The proof of Theorem~\ref{t.min} relies on a specific energy decomposition that we prove based on convex duality in Lemma~\ref{l.convexduality}. Granting that lemma, the proof of the theorem is a direct computation as we next show. 
	\begin{proof}[Proof of Theorem~\ref{t.min}]
		We recall from Lemma~\ref{l.energyrep} that the minimum energy~$m_d(\rho,\delta)$, defined in~\eqref{e.md_def} rewrites as 
		\begin{multline} \label{e.md_newdef}
			m_d(\rho,\delta) 
			= \frac1{|\log \rho|}\inf\biggl\{  \int_{(0,|\log\rho|)\times (0,2\pi)} \bigl( c_\delta(\psi(s,\theta))\psi_s^2 + 2b_\delta(\psi(s,\theta)) \psi_s (1+\psi_\theta) \\
			\qquad+ a_\delta(\psi(s,\theta))(1+\psi_\theta)^2\bigr) \,ds\,d\theta\\
			: \psi \in H^1\bigl((0,|\log\rho|) 
			\times (0,2\pi)\bigr)  \mbox{ with } \psi(s,2\pi)-\psi(s,0) = 2\pi (d-1) \mbox{ for a.e. } s\in (0,|\log \rho|) \biggr\}\,. 
		\end{multline}
		The infimum is attained by a standard application of the direct method in the calculus of variations. 
		
		\noindent The proof of Theorem~\ref{t.min} proceeds by a calibration argument, and we need to define an auxiliary function. Setting~$h=h_n, f=f_{h_n}, Q = Q_{h_n}$ for brevity throughout this section, we define 
		\begin{equation} \label{e.Gdef}
			G(t) := - \int_1^{a(t)} \Bigl( 1 + \sigma \sqrt{\frac{z+h}{z}} \Bigr)\,dz\,.
		\end{equation}
		Evidently, the function~$t \mapsto G(t)$ is smooth and periodic. Furthermore, differentiating, 
		\begin{equation*}
			G'(t) = - a'(t) \bigl(1 + f(t)\bigr)= 2b(t) (1+ f(t))\,,
		\end{equation*}
		where we simply used that~$a'(t)= -2b(t).$ 
		We now complete squares for the integrand in the rewritten~\eqref{e.energystheta}, to find that for all~$t,p,v\in \R$ we have
		\begin{multline} \label{e.completesquares}
			c(t) p^2 + 2 b(t)p(1+v) + a(t)(1+v)^2 \\
			= \begin{pmatrix}
				p & v-f(t)
			\end{pmatrix}M(t) \begin{pmatrix}
				p \\
				v-f(t)
			\end{pmatrix} + G'(t)p + Q(t)v - h \,,
		\end{multline}
		where we recall the matrix~$M(t)$ defined in the Remark~\ref{r.matrixrep}. This pointwise identity is the Fenchel dual for the full two-dimensional energy density identified in Lemma~\ref{l.energyrep}; we will derive it towards the end of the proof systematically from this viewpoint. Proceeding (either after a direct verification of this identity or postponing its proof for later), we plug in~$t=\psi(s,\theta), p = \partial_s\psi(s,\theta), v= \partial_\theta\psi(s,\theta)$ and integrate with respect to~$(s,\theta) \in C_{|\log \rho|} $, to obtain 
		\begin{multline} \label{e.energyexp}
			E_\delta (u;A_\rho) 
			= \int_{0}^{|\log \rho|}\int_0^{2\pi} Q(\psi(s,\theta)) \partial_\theta\psi(s,\theta) \,d\theta \,ds- 2\pi h|\log \rho| \\
			+ \int_0^{|\log\rho|}\int_0^{2\pi} G'(\psi(s,\theta))\partial_s \psi(s,\theta) \,d\theta\,ds \\
			+ \int_{C_{|\log \rho|}} \begin{pmatrix}
				\partial_s \psi & \partial_\theta \psi - f(\psi(s,\theta)) 
			\end{pmatrix} M(\psi(s,\theta))\begin{pmatrix}
				\partial_s\psi(s,\theta)\\
				\partial_\theta\psi - f(\psi(s,\theta)) 
			\end{pmatrix}\,ds\,d\theta\,.
		\end{multline}
		By Remark~\ref{r.matrixrep}, the matrix~$M$ is positive definite, and so the last term is nonnegative. We turn to the remaining two terms. 
		
		\smallskip \noindent		We claim that the first integral minus~$2\pi h|\log\rho|$ is~$\gamma_d(\delta)|\log \rho|.$ To see this, from the characterization~\eqref{e.md_newdef}, an admissible competitor~$\psi$ satisfies the periodicity-type condition
		\begin{equation*}
			\psi(s,2\pi)-\psi(s,0) = 2\pi (d-1), \quad \mbox{for a.e.} \ s \in (0,|\log \rho|)\,.
		\end{equation*} 
		
		\smallskip \noindent	We set
		\begin{equation*}
			B_h(t) := \int_0^t Q_h(z)\,dz\,.
		\end{equation*}
		Since the function~$Q_h$ is smooth, bounded, and~$2\pi-$periodic, we know that~$B_h$ is~$C^1$ and satisfies 
		\begin{equation*}
			B_h(t+2\pi(d-1)) - B_h(t) = \int_t^{t+2\pi(d-1)} Q_h(z)\,dz = (d-1)\int_0^{2\pi} Q_h(z)\,dz\,.
		\end{equation*}
		Now the chain rule implies that for almost every~$s\in (0,|\log\rho|),$ we know
		\begin{equation*}
			\partial_\theta B_h(\psi(s,\theta)) = Q_h(\psi(s,\theta))\partial_\theta\psi(s,\theta)\,.
		\end{equation*}
		Therefore, for almost every~$s,$ we know
		\begin{multline*}
			\int_0^{2\pi} Q_h(\psi(s,\theta))\partial_\theta \psi(s,\theta) \,d\theta = B_h(\psi(s,2\pi)) - B_h(\psi(s,0))\\
			=B_h(\psi(s,0)+2\pi(d-1)) - B_h(\psi(s,0))
			= (d-1)\int_0^{2\pi} Q_h(t)\,dt\,. 
		\end{multline*}
		Integrating both sides with respect to~$s\in (0,|\log \rho|)$ and then subtracting~$2\pi h|\log \rho|$ from both sides completes the proof of the claim:
		\begin{multline*}
			\int_0^{|\log \rho|} \biggl[ \int_0^{2\pi } Q_h(\psi(s,\theta)) \partial_\theta\psi(s,\theta)\,d\theta\biggr]\,ds  - 2\pi h|\log \rho|\\
			=|\log \rho| k \int_0^{2\pi} Q_h(t)\,dt  - 2\pi h |\log \rho| = |\log \rho|\gamma_d(\delta)\,.
		\end{multline*}
		
		\smallskip \noindent		It remains to compute the middle term in~\eqref{e.energyexp}. For this term, by Fubini's theorem, we switch the order of integration and use the fundamental theorem of calculus to write
		\begin{equation} \label{e.remainderestimate}
			\int_0^{2\pi}\int_0^{|\log\rho|} G'(\psi(s,\theta)) \partial_s\psi(s,\theta)\,ds\,d\theta = \int_0^{2\pi}\bigl(  G(\psi(|\log\rho|,\theta)) - G(\psi(0,\theta)) \bigr)\,d\theta \,.
		\end{equation}
		In order to control this last integral, we make some elementary observations: from~\eqref{e.Gdef} we know that 
		\begin{equation*}
			G(t)= Z_\sigma(a(t))  \, \quad Z_\sigma(y):=-\int_1^y
			\left(1+\sigma\sqrt{\frac{z+h}{z}}\right)\,dz\,,
		\end{equation*}
		and~$y \mapsto Z_\sigma(y)$ is monotone for both choices of sign~$\sigma\in\{\pm 1\}$, since, indeed,
		\begin{equation*}
			Z_{+1}'(y) = - \Bigl(1 + \sqrt{\frac{y+h}{y}}\Bigr) <0, \quad Z_{-1}'(y) = -1 + \sqrt{\frac{y+h}{y}} \geqslant 0\,. 
		\end{equation*}
		Inserting these observations, we obtain
		\begin{multline*}
			\Bigl| \int_0^{2\pi}\bigl(G(\psi(|\log\rho|,\theta))-G(\psi(0,\theta))\bigr)\,d\theta\Bigr|
			\leqslant2\pi\osc G\\
			=2\pi\int_{1-|\delta|}^{1+|\delta|}\left(\sqrt{1+\frac hy}+\sigma\right)\,dy=C_d(\delta)\\
			\leqslant4\pi|\delta|(1+\sigma)+4\pi\sqrt h
			\bigl(\sqrt{1+|\delta|}-\sqrt{1-|\delta|}\bigr)
			\leqslant\overline C_d\,. 
		\end{multline*}
		Finally, plugging in this estimate into~\eqref{e.energyexp} yields, for every admissible map~$u$,
		\begin{equation*}
			E_\delta(u;A_\rho)\geqslant\gamma_d(\delta)|\log\rho|-C_d(\delta)\,. 
		\end{equation*}
		For the reverse bound on the infimum, choosing the zero-homogeneous extension of a  minimizer to~\eqref{e.1dprob} gives exactly~$\gamma_d(\delta)|\log\rho|$. In conjunction with the preceding bound on~$C_d(\delta)$ and Remark~\ref{rem:d=0d=1}, this proves~\eqref{e.gamma_d} and the uniform estimate~\eqref{e.iterated}.
	\end{proof}
	
	\begin{lemma}
		\label{l.properties}
		The function~$\gamma_d(\delta)$ satisfies:
		\begin{enumerate}
			\item[(a)] We have~$\gamma_0 = 0, \gamma_1(\delta) = 2\pi (1-|\delta|), \gamma_2(\delta) \equiv 8\pi$ and in general, we have~$\gamma_d(\delta)$ satisfies 
			\begin{equation} \label{e.quadratic}
				2\pi (1-|\delta|) d^2 \leqslant \gamma_d(\delta) \leqslant 2\pi d^2\,. 
			\end{equation}
			\item[(b)] The function~$\gamma_d(\delta)$ is even and concave in~$\delta$ when~$d$ is fixed. For~$d\not\in \{0,1,2\}$ it is strictly concave in~$\delta,$ and therefore, it is strictly decreasing when~$\delta>0$. 
			\item[(c)] For each~$n = |d-1|\geqslant 1,$ we have 
			\begin{equation}\label{e.recursion}
				\gamma_{1+n}(\delta)  - \gamma_{1-n}(\delta) = 8\pi n = 8\pi |d-1|\,.
			\end{equation}
			\item[(d)] For fixed~$\delta,$ the integer sequence~$d\mapsto \gamma_d(\delta)$ satisfies the strict convexity inequality 
			\begin{equation} \label{e.strictconvex}
				\frac12\bigl(	\gamma_{d+1}(\delta) + \gamma_{d-1}(\delta) \bigr) > \gamma_d(\delta)\,. 
			\end{equation}
			In particular, if~$r,s \neq 0$ have the same sign, then 
			\begin{equation} \label{e.strictsuperlinearity}
				\gamma_{r+s}(\delta) > \gamma_r(\delta) + \gamma_s(\delta)\,.
			\end{equation}
			Consequently, for any integer~$D\neq 0,$ we have 
			\begin{equation}
				\label{e.nosplitting}
				\min\biggl\{ \sum_{j=1}^m\gamma_{d_j} : m \geqslant 1, d_j \in \Z\setminus \{0\} , \sum_{j=1}^m d_j = D\biggr\}= |D|\gamma_{\mathrm{sgn}\, D}\,. 
			\end{equation}
		\end{enumerate}
	\end{lemma}
	
	\begin{proof}
		\underline{Proof of (a):} When~$d=0,$ constant maps carry zero energy, and so~$\gamma_0(\delta)\equiv 0.$ When~$d=1,$ if~$\delta\geqslant0$ then the divergence-free map~$u(r,\theta) = (-\sin\theta,\cos\theta)$ achieves~$\gamma_1(\delta) = 2\pi(1-\delta)$, and we have the lower bound 
		\begin{equation*}
			\int_{A_\rho} (1+\delta) (\mathrm{div}\, u)^2 + (1-\delta)(\mathrm{curl}\, u)^2\,dx \geqslant (1-\delta)\int_{A_\rho} (\mathrm{div}\, u)^2 + (\mathrm{curl}\, u)^2 \,dx \geqslant 2\pi(1-\delta)|\log\rho|\,,
		\end{equation*}
		where the last bound follows from the standard estimate from~\cite{BBH}, recalled in Remark~\ref{rem:d=0d=1}. When~$\delta<0$ we use the curl-free map~$u(r,\theta)=(\cos\theta,\sin\theta)$ instead.
		
		\noindent The inequality~\eqref{e.quadratic} follows by a similar argument:
		\begin{multline*}
			\int_{A_\rho} (1+\delta)(\mathrm{div}\, u)^2 + (1-\delta)(\mathrm{curl}\, u)^2 \,dx \\
			\geqslant (1 - |\delta|) \int_{A_\rho} (\mathrm{div}\,u)^2 + (\mathrm{curl}\, u)^2 \,dx \geqslant 2\pi d^2(1-|\delta|)|\log\rho|\,.
		\end{multline*}
		Dividing by~$|\log\rho|$ and passing to the limit gives the lower bound. For~$d\neq1$ the upper bound follows by testing against~$u(r,\theta)=(\cos(d\theta),\sin(d\theta))$. The case~$d=1$ was already treated above.
		
		\smallskip \noindent We turn to the case~$d=2,$ in which case the assertion is that~$\gamma_2(\delta)$ is independent of~$\delta$, and is identically equal to~$8\pi$. In this case, we look for a function~$\psi: [0,2\pi]\to \R$ satisfying~$\psi(2\pi) - \psi(0) = 2\pi,$  so that 
		\begin{equation*}
			\gamma_2(\delta) = \min_{\psi} \int_0^{2\pi} a_\delta(\psi(\theta))(1+\psi'(\theta))^2\,d\theta\,.
		\end{equation*}
		Expanding the square and reordering terms we obtain
		\begin{equation*}
			a_\delta(\psi(\theta))\bigl( 1+\psi'(\theta)\bigr)^2= a_\delta(\psi(\theta))\bigl( \psi'(\theta)-1\bigr)^2 + 4a_\delta(\psi(\theta)) \psi'(\theta)\,.
		\end{equation*}
		Integrating both sides on~$[0,2\pi]$ we obtain 
		\begin{equation*}
			\int_0^{2\pi} a_\delta(\psi(\theta)) \bigl( 1+\psi'(\theta)\bigr)^2\,d\theta = \int_0^{2\pi} a_\delta(\psi(\theta))\bigl( \psi'(\theta)-1\bigr)^2\,d\theta+ 4\cdot 2\pi \,. 
		\end{equation*}
		The first term is nonnegative, and vanishes precisely when~$\psi(\theta)= \theta+\alpha, $ for some~$\alpha \in \R.$ It follows that~$\gamma_2(\delta)\equiv 8\pi,$ with equality attained by maps~$u(r,\theta) = e^{i 2\theta},$ up to a constant global rotation. This completes the proof of item (a). 
		
		\medskip 
		\noindent \underline{Proof of (b):} The proof of the evenness of~$\delta \mapsto \gamma_d(\delta)$ follows from the identity 
		\begin{equation*}
			E_\delta(u;A_\rho) = E_{-\delta}(Ru;A_\rho)\,,
		\end{equation*}
		where~$R$ is the rotation matrix by~$\frac{\pi}2.$ As such a rotation does not alter the degree of the maps, it follows that~$\gamma_d(\delta) = \gamma_d(-\delta)$. Concavity of~$\delta \mapsto \gamma_d(\delta)$ follows, since, by its definition in~\eqref{e.1dprob}, the quantity~$\gamma_d(\delta)$ is an infimum of a family of affine functions of~$\delta$:
		\begin{multline*}
			\gamma_d(\delta) = \inf\biggl\{ \int_0^{2\pi} (1 + \psi'(\theta))^2\,d\theta + \delta \int_0^{2\pi} \cos \bigl(2\psi(\theta)\bigr)  (1 + \psi'(\theta))^2\,d\theta \\
			: \psi \in H^1([0,2\pi]): \psi(2\pi) - \psi(0)= 2\pi (d-1)\biggr\}\,. 
		\end{multline*}
		Therefore, for fixed~$d$ we have~$\delta\mapsto \gamma_d(\delta)$ is concave. We turn to the proof of strict concavity if~$d\notin\{0,1,2\}.$ Suppose by contradiction there are~$\delta_1\neq \delta_2\in (-1,1), \lambda\in(0,1)$ such that if~$\delta_\lambda= \lambda \delta_1+(1-\lambda)\delta_2,$ then
		\begin{equation*}
			\gamma_d(\delta_\lambda)= \lambda\gamma_d(\delta_1) + (1-\lambda) \gamma_d(\delta_2)\,.
		\end{equation*}
		If~$\psi $ is minimizing for~$\gamma_d(\delta_\lambda)$, then by the affineness of  the energy density in~$\delta$, we write
		\begin{multline*}
			\gamma_d(\delta_\lambda) = \int_0^{2\pi} (1+\delta_\lambda \cos (2\psi(\theta))) \bigl( 1+\psi'(\theta)\bigr)^2\,d\theta\\  = \lambda \int_0^{2\pi} (1+\delta_1\cos(2\psi(\theta)))\bigl(1+\psi'(\theta)\bigr)^2\,d\theta +(1-\lambda)\int_0^{2\pi} (1+\delta_2\cos(2\psi(\theta)))\bigl(1+\psi'(\theta)\bigr)^2\,d\theta\,.
		\end{multline*}
		Subtracting the last two displays, we find
		\begin{multline*}
			0 = \lambda \biggl( \int_0^{2\pi} (1+\delta_1\cos(2\psi(\theta)))\bigl(1+\psi'(\theta)\bigr)^2\,d\theta - \gamma_d(\delta_1) \biggr) \\ + (1-\lambda) \biggl(\int_0^{2\pi} (1+\delta_2\cos(2\psi(\theta)))\bigl(1+\psi'(\theta)\bigr)^2\,d\theta - \gamma_d(\delta_2)\biggr)
		\end{multline*}
		As~$\lambda\in (0,1),$ and the expressions in each of the parentheses is~$\geq 0,$ in fact, we know that~$\psi$ also minimizes~$\gamma_d(\delta_i), i=1,2.$ Therefore,~$\psi$ solves both of the associated Euler-Lagrange equations which, as before, integrate to yield
		\begin{equation} \label{e.conservedqty}
			(1+\delta_i\cos(2\psi(\theta)))\bigl((\psi'(\theta))^2-1\bigr)=h_i,\qquad i=1,2.
		\end{equation}
		By Lemma~\ref{l.calculus},~$h_i=h_{|d-1|}(\delta_i)>0$ since~$|d-1|\geqslant2$. By winding, there exist angles~$\theta,\theta'$ at which~$\cos(2\psi(\theta))=0$ and~$\cos(2\psi(\theta'))=1$, respectively. Evaluating~\eqref{e.conservedqty} at~$\theta$ yields~$h_1=h_2>0$, while evaluating at~$\theta'$ yields~$\delta_1=\delta_2$, contradicting~$\delta_1\neq \delta_2$.
		
		\medskip  
		
		\noindent \underline{Proof of (c).} Recalling~$a_\delta(t) = 1 + |\delta|\cos(2t)$, and the integrals~$I_\delta(h)$ and~$J_\delta(h)$ we introduced earlier,
		\begin{equation} \label{e.IJdef}
			I_\delta(h) = \int_0^{2\pi} \sqrt{\frac{a_\delta(t)}{a_\delta(t) +h}}\,dt, \qquad \qquad J_\delta(h) = \int_0^{2\pi} \sqrt{a_\delta(t)\bigl(a_\delta(t)+h\bigr)}\,dt \,,
		\end{equation}
		and recall from Lemma~\ref{l.calculus} that~$h_n$, where~$n=|d-1|$, satisfies the identity
		\begin{equation*}
			I_\delta(h_n) = \frac{2\pi}{|d-1|}\,.
		\end{equation*}
		In particular,~$h_n$ only depends on~$|d-1|.$ Thanks to Proposition~\ref{e.equality} we know 
		\begin{equation*}
			\gamma_d(\delta) = 4\pi (d-1) + 2|d-1|J_\delta(h_{|d-1|}) - 2\pi h_{|d-1|}(\delta)\,.  
		\end{equation*}
		In terms of~$n=|d-1|$ we have then
		\begin{eqnarray*}
			\gamma_{1+n} (\delta) = 4\pi n + 2n J_\delta(h_n) - 2\pi h_n\\
			\gamma_{1-n} (\delta) = -4\pi n + 2n J_\delta(h_n) - 2\pi h_n\,.
		\end{eqnarray*}
		Subtracting the two completes the proof of (c). 
		
		\medskip  
		\noindent \underline{Proof of (d):} We extend the discrete parameter~$n=|d-1|$ to a real variable~$x \geqslant 1.$ Then, we define~$h(x)\geqslant 0$ as the unique solution of 
		\begin{equation*}
			I_\delta(h(x)) = \frac{2\pi}x\,,
		\end{equation*}
		and set 
		\begin{equation*}
			H(x) = 2xJ_\delta (h(x)) - 2\pi h(x)\,. 
		\end{equation*}
		The well-definedness of~$h(x)$ for~$x \geqslant 1 $ follows the same argument as when~$ x \in \N.$ Recalling~$J_\delta'(h) = \frac12 I_\delta(h),$  and~$I_\delta'(h(x))h'(x) = - \frac{2\pi}{x^2},$ we obtain 
		\begin{equation*}
			H'(x) = 2 J_\delta(h(x)) + h'(x) \bigl( 2x J_\delta'(h(x)) - 2\pi \bigr) = 2J_\delta(h(x))\,.
		\end{equation*}
		Differentiating once more,
		\begin{equation*}
			H''(x) = 2J_\delta'(h(x)) h'(x)  = I_\delta(h(x)) h'(x) = - \frac{4\pi^2}{x^3 I_\delta '(h(x))} > 0\,,
		\end{equation*}
		as~$I_\delta'(h)<0$. Hence~$H$ is strictly convex on~$[1,\infty)$.
	Therefore, for~$d\notin\{0,1,2\}$,
		\begin{equation*}
			\gamma_{d+1} - 2\gamma_d + \gamma_{d-1}  = H(n+1) -2H(n)+ H(n-1) =  \int_0^1 \bigl( H'(n+t) - H' (n-1+t)\bigr)\,dt > 0\,. 
		\end{equation*}
		The cases~$d\in \{0,1,2\}$ follow directly using~(a),~(c) and~\eqref{e.quadratic}.
		
		\smallskip 
		\noindent We finally show~\eqref{e.strictsuperlinearity}. If~$r,s>0$ then we telescope and use strict convexity to find 
		\begin{equation*}
			\gamma_{r+s} - \gamma_r  =\sum_{j=1}^s (\gamma_{r+j} - \gamma_{r+j-1}) \\
			> \sum_{j=1}^s (\gamma_{j}-\gamma_{j-1}) = \gamma_s - \gamma_0 = \gamma_s\,. 
		\end{equation*} 
		When~$r,s<0$ a similar argument holds. Iterating this inequality we obtain 
		\begin{equation} \label{e.iteration}
			\gamma_\ell \geqslant \ell \gamma_1,\quad  \mbox{ and }\quad 
			\gamma_{-\ell} \geqslant \ell \gamma_{-1}, \quad \mbox{ if } \ell > 0\,. 
		\end{equation}
		Finally, to prove the final statement we simply adapt the corresponding argument in~\cite[Chapter 1]{BBH}. Let~$m\in \N$ and let~$d_j\in \Z\setminus \{0\}$, with~$\sum_{j=1}^m d_j=D.$ We also introduce
		\begin{equation*}
			P:=\sum_{d_j>0} d_j, \quad N := -\sum_{d_j<0} d_j\,,
		\end{equation*}
		so that~$P-N=D.$ Consequently we infer
		\begin{equation*}
			\sum_{j=1}^m \gamma_{d_j} \geqslant P \gamma_1 + N\gamma_{-1}\,,
		\end{equation*}
		with strict inequality unless~$|d_j|=1$ for every~$j$. Thanks to strict convexity~$\gamma_1+\gamma_{-1}>0= \gamma_0$.
		\noindent At this point, we simply observe that if~$D>0$ then, 
		\begin{equation*}
			\sum_{j=1}^m \gamma_{d_j} \geqslant P \gamma_1+N\gamma_{-1} = D\gamma_1+ N(\gamma_1+\gamma_{-1}) \geqslant D\gamma_1\,,
		\end{equation*}
		with strict inequality unless~$N=0$. If~$D<0,$ then similarly,
		\[
		\sum_{j=1}^m\gamma_{d_j}\geqslant (-D)\gamma_{-1}
		+P(\gamma_1+\gamma_{-1})\geqslant |D|\gamma_{-1},
		\]
		with strict inequality unless~$P=0$. In either case equality further requires~$|d_j|=1$ for every~$j$. Equality is achieved with~$m=|D|$ and~$d_j \equiv \mathrm{sgn}\, (D)$. The proof of the lemma is complete. 
	\end{proof}
	\noindent We now prove the pointwise identity~\eqref{e.completesquares} by convex duality. Let us recall the coefficients~$a,b,c$ from Remark~\ref{r.matrixrep}, and for~$\sigma \in \{\pm 1\}$, we defined the quantities 
	\begin{equation*}
		f(t)=\sigma\sqrt{1+\frac{h}{a(t)}},
		\qquad
		Q(t)=2a(t)(1+f(t))\,,
	\end{equation*}
	and 
	\begin{equation*}
		G(t)=-\int_1^{a(t)}
		\left(1+\sigma\sqrt{1+\frac{h}{y}}\right)\,dy\,.
	\end{equation*}
	Recall we have shown that~$G$ is smooth and periodic. 
	\begin{lemma} \label{l.convexduality}
		For all $t,p,v\in\mathbb R$,
		\begin{multline}\label{e.completesquares-2}
			c(t)p^2+2b(t)p(1+v)+a(t)(1+v)^2\\
			=
			\begin{pmatrix}p&v-f(t)\end{pmatrix}
			M(t)
			\begin{pmatrix}p\\v-f(t)\end{pmatrix}
			+G'(t)p+Q(t)v-h.
		\end{multline}
		In particular,
		\[
		c(t)p^2+2b(t)p(1+v)+a(t)(1+v)^2
		\geqslant G'(t)p+Q(t)v-h,
		\]
		with equality if and only if $p=0$ and $v=f(t)$.
	\end{lemma}
	
	\begin{proof}
		Throughout the argument we work at fixed~$t \in \R,$ and the proof of the identity is based on convex duality in the variables~$z:=(p,v)\in \R^2;$ in the application we will evaluate the identity at~$t = \psi(s,\theta)$ and~$z:=(p,v) = (\partial_s \psi(s,\theta),\partial_\theta \psi (s,\theta))$ for fixed~$\theta\in[0,2\pi]$. Then, recognizing that the left hand side of~\eqref{e.completesquares-2} is the quadratic form
		\begin{equation*}
			\mathcal{L}_t(z) = (z+e_2)^TM(t) (z+e_2)\,,
		\end{equation*}
		the positive definiteness of~$M(t)$ (uniformly in~$t$) entails that~$\mathcal{L}_t$ is strictly convex. 
		Its Fenchel conjugate is
		\begin{align*}
			\mathcal L_t^*(\xi)
			&=\sup_{z\in\mathbb R^2}
			\bigl\{\xi\cdot z-\mathcal L_t(z)\bigr\}\\
			&=\sup_{z\in\mathbb R^2}
			\bigl\{\xi\cdot y-y^TM(t)y\bigr\}-\xi_2\\
			&=\frac14\xi^TM(t)^{-1}\xi-\xi_2\,,
		\end{align*}
		where we made the translation~$y=z+e_2$. At the contact point~$z_t = \begin{pmatrix}0\\f(t)\end{pmatrix}$, the dual variable is~$\xi_t = \nabla \mathcal{L}_t(z_t) = 	\begin{pmatrix}
			2b(t)(1+f(t))\\
			2a(t)(1+f(t))
		\end{pmatrix}$. 
		As~$G'(t) = -a'(t)
		\left(1+\sigma\sqrt{1+\frac{h}{a(t)}}\right)
		=2b(t)(1+f(t)),$ the dual variable rewrites as~$\xi_t=(G'(t),Q(t))^T$.
		Fenchel equality at $(z_t,\xi_t)$ yields
		\begin{align*}
			\mathcal L_t^*(\xi_t)
			&=\xi_t\cdot z_t-\mathcal L_t(z_t)\\
			&=2a(t)(1+f(t))f(t)-a(t)(1+f(t))^2\\
			&=a(t)(f(t)^2-1)=h\,,
		\end{align*}
		where in the last line we used the definition of~$f(t)$. Expanding the quadratic form~$\mathcal{L}_t$ around~$z_t$, 
		\begin{equation*}
			\mathcal L_t(z)
			=
			\mathcal L_t(z_t)+\xi_t\cdot(z-z_t)
			+(z-z_t)^TM(t)(z-z_t)\,. 
		\end{equation*}
		Finally, since by the preceding computations~$\mathcal L_t(z_t)-\xi_t\cdot z_t
		=-\mathcal L_t^*(\xi_t)=-h$,
		we obtain
		\[
		\mathcal L_t(z)
		=
		\xi_t\cdot z-h
		+(z-z_t)^TM(t)(z-z_t),
		\]
		which is~\eqref{e.completesquares}.
	\end{proof}
	\section{Quantitative variational convergence of the circle profiles in the~$|\delta|\to 1$ limit}
	\label{s.asymptotic-1d}
	In this section, we investigate the behavior of the bounds for the minimizers of the one-dimensional problems~\eqref{e.1dprob} and their minimum value~$\gamma_d$, in the limits~$\delta\to\pm1.$ These limits correspond to degenerate parameter regimes in which one of the divergence or curl are vanishingly cheap. 
	
	\smallskip \noindent Throughout this section we fix~$d\in \Z$. We recall that 
	\begin{equation}
		\label{e.Fqdef}
		\mathcal{F}_\delta(\psi ) := \int_0^{2\pi} a_\delta(\psi(\theta))\bigl(1+\psi'(\theta)\bigr)^2\,d\theta, \quad a_\delta(t) := 1+|\delta|\cos (2t)\,,
	\end{equation}
	where the admissible competitors satisfy
	$	\psi \in H^1([0,2\pi]) \mbox{ such that } \psi(2\pi) - \psi(0) = 2\pi (d-1)$. 
	Expanding the square and using the boundary conditions of an admissible~$\psi,$ we find 
	\begin{equation*}
		\mathcal{F}_\delta(\psi ) := 4\pi (d-1) +  \int_0^{2\pi}  a_\delta(\psi(\theta))\bigl(1 + |\psi'(\theta)|^2\bigr)\,d\theta\,. 
	\end{equation*}
	It is convenient at this point to make a change of variables. Define 
	\begin{equation*}
		\Phi_\delta(t) := \frac{2\pi}{S_\delta} \int_0^t \sqrt{a_\delta(s)}\,ds\,,
	\end{equation*}
	where the normalization constant~$S_\delta := \int_0^{2\pi} \sqrt{a_\delta(s)}\,ds$. Then, we see that 
	\begin{equation*}
		\Phi_\delta(t+2\pi) = \Phi_\delta(t)+2\pi\,. 
	\end{equation*}
	For~$|\delta|<1$, evidently,~$\Phi_\delta$ is strictly increasing, and is a diffeomorphism. When~$|\delta|=1,$ the function~$\Phi_1$ is strictly increasing, though its derivative vanishes at isolated points. For our purposes, the function~$\Phi_\delta$ provides a change of variables which serves to get rid of the degeneracy at~$|\delta|=1$, and provide uniform~$H^1$ estimates. To be precise, we let
	\begin{equation*}
		v=\Phi_\delta(\psi), \quad c_\delta = \Bigl(\frac{S_\delta}{2\pi}\Bigr)^2, \quad V_\delta(v):=a_\delta\bigl(  \Phi_\delta^{-1}(v)\bigr)\,. 
	\end{equation*}
	We define the functional
	\begin{equation} \label{e.Jdelta}
		\mathcal{J}_\delta(v):= \mathcal{F}_\delta (\psi ) = \mathcal{F}_\delta\bigl( \Phi_\delta^{-1}(v)\bigr) = 4\pi (d-1) + \int_0^{2\pi} c_\delta |v'(\theta)|^2 +  V_\delta (v(\theta))\,d\theta\,.
	\end{equation}
	Observe that in terms of the variable~$v,$ the energy has the form of the sum of kinetic plus potential energies. Furthermore, as~$|\delta|\to 1,$  evidently,~$S_\delta \to 4\sqrt{2}$ and~$c_\delta \to \frac{8}{\pi^2},$ and so the family~$\{\mathcal{J}_\delta\}$ are uniformly equi-coercive (after normalizing the additive multiples of~$2\pi$). In fact, we observe that formally, the limit as~$|\delta| \to 1$ of~$\Phi_\delta(t)$ is given by
	\begin{equation*}
		\Phi_1(t) := \frac{\pi}{2\sqrt{2}} \int_0^t \sqrt{1+\cos(2s)}\,ds = \frac{\pi}{2\sqrt{2}} \sqrt2 \int_0^t \cos s\,ds = \frac{\pi}2 \sin t\,, \quad |t|< \frac{\pi}2\,. 
	\end{equation*}
	Correspondingly,~$V_1(v) = 2\bigl( 1 - \frac{4v^2}{\pi^2}\bigr),$ for~$|v|\leq \frac{\pi}2,$ extended periodically.

	\smallskip 
	\noindent The main goal of the section is a~$\Gamma-$convergence result for the functionals~$\mathcal{F}_\delta$. The limiting functional is defined on the space
	\begin{equation} \label{e.Xd-1def}
		\mathcal{X}_{d-1} := \{\psi \in C([0,2\pi]) : \psi(2\pi) - \psi(0) = 2\pi (d-1), \Phi_1 \circ \psi \in H^1(0,2\pi)\}\,,
	\end{equation}
	and the limiting functional is 
	\begin{equation} \label{e.limfunct}
		\mathcal{F}_1(\psi) :=  4\pi (d-1)+ \frac8{\pi^2}\int_0^{2\pi} |(\Phi_1 \circ \psi)'|^2 \,d\theta + \int_0^{2\pi} a_1\bigl(\psi(\theta)\bigr)\,d\theta\,. 
	\end{equation}
	\begin{remark}
		\label{e.limitingfunctional}
		If~$\psi \in H^1$ then the functional in~\eqref{e.limfunct} is equivalent to 
		\begin{equation*}
			\int_0^{2\pi} 2\cos^2\psi(\theta) \bigl(1 + \psi'(\theta)\bigr)^2\,d\theta\,. 
		\end{equation*}
		It will turn out that when~$|d-1|\geqslant2,$ the limiting minimizers are not in~$H^1(0,2\pi)$ but belong to~$W^{1,p}_{\mathrm{loc}}(\R)$ for every~$1\leqslant p<2$. The exceptional degrees~$0,1,2$ have smooth limiting minimizers.
	\end{remark}
	
	\noindent  We are ready for the main theorem of this section, which one could reformulate as a~$\Gamma-$convergence result. 
	\begin{theorem}
		\label{t.1dgammaconv}
		As~$|\delta|\to1$, the minimizers~$\psi_\delta$ of~$\mathcal F_\delta$, normalized by~$\psi_\delta(0)=0$ when~$d\neq1$, converge uniformly on~$[0,2\pi]$ to the correspondingly normalized minimizer~$\psi_*$ of~$\mathcal F_1$. When~$d=1,$ we take~$\psi_\delta\equiv\pi/2$ and~$\psi_*\equiv\pi/2$. In fact, we have
		\begin{equation} \label{e.convergenceH1}
			\Phi_\delta(\psi_\delta)\longrightarrow\Phi_1(\psi_*)\quad\mbox{strongly in }H^1(0,2\pi)\,.
		\end{equation}
	\end{theorem}
	\begin{proof}
		The proof is divided in three steps: compactness, lower and upper bounds.
		
		\smallskip 
		\noindent\underline{Compactness:} As~$\gamma_d(\delta)\leqslant C$ uniformly, the transformed minimizers~$v_\delta=\Phi_\delta(\psi_\delta)$ are bounded in~$H^1(0,2\pi)$, by~\eqref{e.Jdelta} and the normalization. Passing to a subsequence,~$v_\delta\rightharpoonup v$ in~$H^1$ and~$v_\delta\to v$ uniformly, by Sobolev embedding. Since~$\Phi_\delta\to\Phi_1$ locally uniformly and~$\Phi_1$ is strictly increasing on~$\R$, the inverses converge locally uniformly to~$\Phi_1^{-1}$. Thus~$\psi_\delta\to\psi_*:=\Phi_1^{-1}(v)$ uniformly, and the trace condition shows that~$\psi_*\in\mathcal X_{d-1}$.

		\medskip \noindent 
		\underline{Lower bound:} The lower limit assertion 
		\begin{multline*}
			\mathcal{F}_1(\psi_*) = 4\pi (d-1) + \frac8{\pi^2}\int_0^{2\pi} |\bigl( \Phi_1\circ \psi_*\bigr)'|^2 \,d\theta + \int_0^{2\pi}a_1(\psi_*(\theta))\,d\theta \\ \leqslant \liminf_{|\delta|\to1} \mathcal{J}_\delta(v_\delta) = \liminf_{|\delta|\to1} \mathcal{F}_\delta(\psi_\delta)\,.
		\end{multline*}
	follows from the  weak lower semicontinuity for the~$H^1$-norm of the Dirichlet energy of the composed map, and  the uniform convergence of~$V_\delta$ to~$V_1$ on bounded intervals.

		\medskip \noindent\underline{Upper bound:} Given~$\psi\in\mathcal X_{d-1}$ set~$v=\Phi_1(\psi)$ and define the admissible recovery sequence
		\[
		\widehat\psi_\delta=\Phi_\delta^{-1}(v).
		\]
		For each~$|\delta|<1,$ the inverse is smooth with bounded derivative, so~$\widehat\psi_\delta\in H^1(0,2\pi)$ and the periodicity-type boundary condition on~$\psi$ is preserved in the limit. By Sobolev embedding,~$\widehat\psi_\delta\to\psi$ uniformly, and so, 
		\begin{equation}
				\mathcal F_\delta(\widehat\psi_\delta)=4\pi(d-1)
			+\int_0^{2\pi}\bigl(c_\delta|v'|^2+V_\delta(v)\bigr)\,d\theta
			\longrightarrow\mathcal F_1(\psi)\,.
			\end{equation}
		As usual, we can use minimality to upgrade the weak convergence to strong convergence of the composite functions.  Finally, uniqueness of the limiting minimizer after normalizing each~$\psi_\delta$ lets us upgrade subsequential convergence to convergence of the entire sequence.
	\end{proof}

	\begin{proposition}
		\label{p.charminlim} Suppose~$d\neq 1$. The function~$\psi_*$ is given by 
		\begin{equation} \label{e.profile}
			\psi_*(\theta) = \mathrm{sgn}(d-1)\arcsin\Bigl(\frac{\sin \theta }{\sin \frac{\pi}{2|d-1|}} \Bigr), \quad |\theta|\leqslant \frac{\pi}{2|d-1|}\,,
		\end{equation}
		extended so that~$\psi_* \in \X_{d-1}$, via 
		\begin{equation} \label{e.extension}
			\psi_*\bigl( \theta + \frac{\pi}{|d-1|} \bigr) = \psi_*(\theta) + \sigma \pi\,.
		\end{equation}
		For~$n=|d-1| = 1$, these profiles are explicitly given by~$\psi_*(\theta) = -\theta$ if~$d=0$ and by~$\psi_*(\theta) = \theta$ if~$d=2$. For~$d=1$ the minimizers are precisely the constants~$\psi_*\equiv\pi/2\pmod\pi$. 
		If~$n\geqslant 2,$ the profiles~$\psi_*$ have a~$\sfrac12$-H\"{o}lder cusp at the angles~$\{(2j+1)\frac{\pi}{2|d-1|}\}_{j\in\Z}$. To be precise, we have 
		\begin{equation} \label{e.Holder}
			\psi_*(\theta_j + x) - \psi_*(\theta_j) = \sigma \mathrm{sgn}(x) \sqrt{2 \cot \frac{\pi}{2|d-1|} } \cdot |x|^{\sfrac12}  + O_{d} (|x|^{\sfrac32})\,.
		\end{equation}
		Consequently, the function~$\psi_* \in W^{1,p}(0,2\pi)$ for every~$p \in [1,2)$. Furthermore, normalizing the minimizers by~$\psi_\delta(0) = 0, \psi_*(0) = 0,$ we have 
		\begin{equation*}
			\psi_\delta \to \psi_* \quad \mbox{ strongly in } W^{1,p}(0,2\pi), \quad 1\leqslant p < 2\,. 
		\end{equation*}
	\end{proposition}
	\begin{proof}
		The proof proceeds by a completing-squares argument as before. Indeed, mirroring Lemma~\ref{l.calculus}, a simple calculus argument shows that the choice~$h_* = 2\cot^2 \Bigl( \frac{\pi}{2|d-1|}\Bigr),$ uniquely achieves 
		\begin{equation*}
			\int_0^{2\pi} \sqrt{\frac{1 + \cos (2t)}{1 + \cos (2t) + h}}\,dt = \frac{2\pi}{|d-1|}\,.
		\end{equation*}
		To see this, we notice that~$1 + \cos(2t) = 2 \cos^2 t$, and so the integral simplifies as 
		\begin{multline*}
			\int_0^{2\pi} \sqrt{\frac{1 + \cos (2t)}{1 + \cos (2t) + h}}\,dt= 4\int_0^{\frac{\pi}2} \frac{\cos t}{\sqrt{\cos^2 t + \frac{h}2}}\,dt = 4\int_0^1 \frac{\,dx}{\sqrt{1 + \frac{h}2- x^2 }}\\ = 4\arcsin \Bigl( \frac1{\sqrt{1+\frac{h}2}}\Bigr) = \frac{2\pi}{|d-1|} \implies \frac1{\sqrt{1+\frac{h}2}} = \sin \Bigl( \frac{\pi}{2|d-1|} \Bigr)\,.
		\end{multline*}
		The claim follows by squaring both sides and rearranging. 
		
		\noindent Having obtained~$h_*,$ we are ready to solve for the minimizing limiting profile, which is done in the~$v-$variable. Completing the squares in the functional~$\mathcal{J}_1,$ and remembering that~$\sigma = \mathrm{sgn}(d-1),$
		\begin{multline} \label{e.gammad1}
			\mathcal{J}_1(v) = 4\pi (d-1) + \int_0^{2\pi} \bigl(c_1|v'(\theta)|^2 + V_1(v(\theta))\bigr)\,d\theta \\
			= 4\pi (d-1) + \int_0^{2\pi} \bigl[2\sigma \sqrt{c_1} \sqrt{V_1(v(\theta)) + h_*} v'(\theta)  - h_*\bigr]\,d\theta+ \int_0^{2\pi}\bigl(\sqrt{c_1}v' - \sigma \sqrt{V_1(v)+h_*}\bigr)^2\,d\theta\\
			= 4\pi (d-1) + 2|d-1|J_1(h_*)  - 2\pi h_* + \int_0^{2\pi}\bigl(\sqrt{c_1}v'(\theta) - \sigma \sqrt{V_1(v(\theta))+h_*}\bigr)^2\,d\theta\\
			\geqslant 4\pi (d-1) + 2|d-1|J_1(h_*)  - 2\pi h_* \,,
		\end{multline}
		where we recall from~\eqref{e.IJdef} that~$J_1(h):=\int_0^{2\pi}\sqrt{a_1(t)(a_1(t)+h)}\,dt$, and used the change of variables formula to write in terms of this quantity. In the last line, we have strict inequality unless 
		\begin{equation*}
			\sqrt{c_1}v'(\theta) = \sigma \sqrt{V_1(v(\theta)) +h_*}\,.
		\end{equation*}
		When~$n\geqslant2,$ we have~$h_*>0$ and the right-hand side of the ODE is globally Lipschitz because~$V_1$ is Lipschitz and periodic. Thus there is a unique solution with~$v(0)=0$. On~$|\theta|\leqslant\frac{\pi}{2|d-1|},$ integrating this ODE yields
		\begin{equation*}
			v(\theta) = \frac{\sigma \pi}{2} \frac{\sin \theta}{\sin \frac{\pi}{2|d-1|}} \,.
		\end{equation*}
		Extending it by~$v(\theta+\pi/|d-1|)=v(\theta)+\sigma\pi$ gives the desired winding and achieves equality in~\eqref{e.gammad1}. Composing with~$\Phi_1^{-1}$ proves~\eqref{e.profile}--\eqref{e.extension}. 
		
		\medskip \noindent The statements about the exceptional cases~$d=0,1,2$ follow directly, so we turn to the proof of~\eqref{e.Holder}, and only check this condition at~$j=0$, since the other~$j$ values follow a similar argument. For this, when~$x>0$ is sufficiently small, we note that 
		\begin{multline*}
			\sin\bigl( \frac{\pi}{2|d-1|} - x\bigr) = \sin  \frac{\pi}{2|d-1|} \cos x - \cos  \frac{\pi}{2|d-1|} \sin x \\
			\implies \frac{	\sin\bigl( \frac{\pi}{2|d-1|} - x\bigr)}{\sin  \frac{\pi}{2|d-1|}} = \cos x - \cot \Bigl(\frac{\pi}{2|d-1|}\Bigr) \sin x\,,
		\end{multline*}
		
		Combining this with~$\arccos(1-z)=\sqrt{2z}+O(z^{3/2})$ as~$z\downarrow0,$ and setting~$\beta=\pi/(2|d-1|)$ and using~$1-\cos x+\cot\beta\sin x=\cot\beta\,x+O(x^2)$, gives~\eqref{e.Holder} from the left. The extension rule~\eqref{e.extension} and oddness of the profile give the expansion from the right and at all other cusp angles. 
		
		\smallskip \noindent Differentiating the explicit formula gives~$|\psi_*'(\theta_j+x)|\sim\sqrt{\cot\beta/2}\,|x|^{-1/2}$. This implies that~$\psi_* \in W^{1,p}(0,2\pi)$ for each~$p\in [1,2)$. 
		
	\smallskip \noindent	To verify strong~$W^{1,p}$ convergence for~$p\in(1,2)$ in the~$|\delta| \uparrow 1$ limit, we first recall
	that~$\psi_\delta'=f_{h_n}(\psi_\delta)$ and
	that~$h_n(\delta)\to h_*$. Thus, by the uniform
	convergence of~$\psi_\delta$ to~$\psi_*$,
	we know that~$\psi_\delta'$ converges uniformly
	to~$\psi_*'$ away 
	the ``cusp angles''.
	
	\smallskip \noindent To verify the desired convergence, we first show that the sequence~$\{\psi_\delta'\}$ is equiintegrable in~$L^p$ for any~$p\in (1,2)$. To see this, for an index~$q \in (p,2)$,  thanks to the monotonicity of~$\psi_\delta$,
	by a change of variables we obtain
	\begin{equation*}
		\begin{aligned}
			\int_0^{2\pi}|\psi_\delta'(\theta)|^q\,d\theta
			&=\sigma\int_0^{2\pi}
			|\psi_\delta'(\theta)|^{q-1}\psi_\delta'(\theta)\,d\theta\\
			&=n\int_0^{2\pi}
			\biggl(1+\frac{h_n(\delta)}{a_\delta(t)}\biggr)^{\frac{q-1}{2}}
			\,dt
			\leqslant C_{n,q}\,.
		\end{aligned}
	\end{equation*}
	In the last inequality, we used the uniform boundedness
	of~$h_n(\delta)$ and the fact that, for~$|\delta|\geqslant1/2,$
	we have~$a_\delta(t)\geqslant\cos^2t$. 
	
	\smallskip \noindent Now, given~$p\in[1,2),$ fix~$q\in(p,2)$ and,
	for~$\varepsilon>0,$ set
	\begin{equation*}
		U_\varepsilon:=(0,2\pi)\cap
		\bigcup_{j=0}^{2n-1}
		(\theta_j-\varepsilon,\theta_j+\varepsilon)\,.
	\end{equation*}
	By H\"older's inequality and the preceding estimate,
	\begin{equation*}
		\begin{aligned}
			\int_{U_\varepsilon}
			|\psi_\delta'-\psi_*'|^p\,d\theta
			&\leqslant |U_\varepsilon|^{1-\frac pq}
			\|\psi_\delta'-\psi_*'\|_{L^q(0,2\pi)}^p\\
			&\leqslant C_{n,p,q}\varepsilon^{1-\frac pq}\,.
		\end{aligned}
	\end{equation*}
	On the other hand, by the uniform convergence
	of~$\psi_\delta'$ to~$\psi_*'$ away from the cusp angles,
	\begin{equation*}
		\lim_{|\delta|\to1}
		\int_{(0,2\pi)\setminus U_\varepsilon}
		|\psi_\delta'-\psi_*'|^p\,d\theta=0\,.
	\end{equation*}
	Combining the preceding two estimates and
	subsequently sending~$\varepsilon\to0$,
	completes the proof of the proposition. 
	\end{proof}
	In fact, it is possible by some elementary but tedious computations, to obtain an asymptotic expansion of the quantity~$\gamma_d(1-\eta)$ for~$\eta \ll 1$ about its endpoint value at~$\eta =0,$ for any~$d\in\Z.$  
	\begin{corollary}
		\label{l.expansion}
		For any~$n=|d-1| \geqslant 2$, setting~$\beta := \frac{\pi}{2n}$ and~$\eta := 1-|\delta|$, and
		\begin{align*}
			h_n(1) &:= 2\cot^2 \beta\,\\
			\gamma_{1-n}(1) &:= 8n \cot \beta - 4\pi (n-1)\,\\
			\gamma_{1+n}(1) &:= 8n \cot \beta + 4\pi (n+1)\,,
		\end{align*}
		we have the expansions
		\begin{align*}
			h_n(1-\eta) = 2\cot^2 \beta + \frac{\eta}2 \csc^2 \beta \Bigl( \log \frac{32 \cos^2\beta}{\eta} - 3 + 2\sin^2\beta \Bigr) + o_n(\eta)\,\\
			\gamma_{1\pm n}(1-\eta)=\gamma_{1\pm n}(1)+2n\cot\beta\,\eta\Bigl(\log\frac{32\cos^2\beta}{\eta}-3\Bigr)+o_n(\eta)\,.
		\end{align*}
		In particular, we have 
		\begin{equation*}
			\gamma_{-1}(\delta) = 16- 4\pi + 4(1-|\delta|) \Bigl( \log \frac{16}{1-|\delta|} - 3\Bigr) + o(1-|\delta|)\,. 
		\end{equation*}
	\end{corollary}
	\begin{proof}
		We recall from~\eqref{e.IJdef} that 
		\begin{multline} \label{e.I1}
			I_1(h) = \int_0^{2\pi} \sqrt{\frac{a_1(t)}{a_1(t)+h}}\,dt  = 4 \int_0^{\frac{\pi}2} \sqrt{\frac{1 + \cos (2t)}{1+ \cos(2t) + h}}\,dt = 4\int_0^1  \frac{\,dx}{\sqrt{1+ \frac{h}2 - x^2}}\\
			= 4 \arcsin \sqrt{\frac{2}{h+2}}\,,
		\end{multline} 
		and 
		\begin{multline} \label{e.J1}
			J_1(h) = \int_0^{2\pi} \sqrt{a_1(t) \bigl( a_1(t) +h\bigr)}\,dt = 4\int_0^{\frac{\pi}{2}} \sqrt{2  \bigl(h + 2\cos^2 t \bigr)} \cos t\,dt \\= 8\int_0^1 \sqrt{1 + \frac{h}2 - x^2}\,dx = 2\sqrt{2h} + 2(h+2)\arcsin \sqrt{\frac{2}{2+h}}\,. 
		\end{multline}
		Therefore, by~\eqref{e.gammad1}, using~$h = h_* = 2\cot^2 \frac{\pi}{2|d-1|} \implies \arcsin \sqrt{\frac{2}{h_*+2}} = \beta = \frac{\pi}{2|d-1|},$ we obtain
		\begin{align*}
			&J_1 (h_*) = 2\sqrt{4 \cot^2 \beta} + 2(2\cot^2 \beta + 2) \beta = 4\bigl(  \cot \beta +  \beta \csc^2\beta \bigr)\\
			&  \implies	\gamma_d(1) = 4\pi (d-1) + 2|d-1| J_1(h_*) - 2\pi h_* \\
			&\quad 	= 4\pi (d-1) + 8|d-1|\Bigl( \cot \frac{\pi}{2|d-1|} + \frac{\pi}{2|d-1|} \csc^2\frac{\pi}{2|d-1|}\Bigr) -4\pi \cot^2 \frac{\pi}{2|d-1|}\\
			&\quad =4\pi (d-1) + 8|d-1| \cot \frac{\pi}{2|d-1|} + 4\pi \bigl( \csc^2 \frac{\pi}{2|d-1|} - \cot^2 \frac{\pi}{2|d-1|}\bigr)\\
			&\quad =4\pi d + 8|d-1| \cot\frac{\pi}{2|d-1|} \,,
		\end{align*}
		where, in the last line, we used the Pythagorean identity~$1+ \cot^2 x = \csc^2 x$. 
		
		\smallskip \noindent 
		The asymptotic expansions stated in the corollary are a consequence of an asymptotic expansion for an auxiliary quantity, which is derived in Lemma~\ref{l.Retah}:
		\begin{equation*}
			R_\eta(h) = \int_0^{2\pi} \frac{\,dt}{\sqrt{a_{1-\eta}(t) \bigl( a_{1-\eta}(t) + h\bigr)}} \,.
		\end{equation*}

		\smallskip \noindent 
		Granting the expansion for this quantity for now, we are ready to obtain expansions of the integral quantities~$I_{1-\eta}(h)$ and~$J_{1-\eta}(h).$ We will subsequently obtain an expansion of~$h_n(1-\eta),$ which will complete the proof. In what follows, all expansions are uniform for~$h$ in compact subsets of~$(0,\infty)$. As~$a_{1-\eta}(t) = 1 + (1-\eta)\cos (2t),$ we know~$\partial_\eta a_{1-\eta}(t)
		=\frac{1-a_{1-\eta}(t)}{1-\eta}$.
		Recalling the definitions of the auxiliary integrals~$I_\delta$ and~$J_\delta$ from~\eqref{e.IJdef}, we differentiate under the integral sign to obtain
		\begin{multline} \label{e.detaJ}
			\partial_\eta J_{1-\eta}(h) = \partial_\eta \int_0^{2\pi} \sqrt{a_{1-\eta}(t) \bigl( a_{1-\eta}(t)+h \bigr)}\,dt \\
			= \int_0^{2\pi} \frac1{2\sqrt{a_{1-\eta}(t) \bigl( a_{1-\eta}(t)+h \bigr)}} \Bigl( 2 a_{1-\eta}(t) + h\Bigr)\partial_\eta a_{1-\eta}(t)\,dt\\
			=  \int_0^{2\pi} \frac1{2\sqrt{a_{1-\eta}(t) \bigl( a_{1-\eta}(t)+h \bigr)}} \Bigl( 2 a_{1-\eta}(t) + h\Bigr) \frac{1-a_{1-\eta}(t)}{1-\eta}\,dt\\
			=\frac1{1-\eta}\Bigl\{ - J_{1-\eta}(h) + \biggl( 1+\frac{h}2\biggr)I_{1-\eta}(h)+ \frac{h}2 R_\eta(h) \Bigr\}\,. 
		\end{multline}
		By a similar computation we have 
		\begin{equation}\label{e.detaI}
			\partial_\eta I_{1-\eta}(h) =\frac1{1-\eta}\Bigl\{\frac12 R_\eta(h) + (1+h) \partial_h I_{1-\eta}(h) \Bigr\}\,.
		\end{equation}
		Moreover, by the dominated convergence theorem, we know that for~$h>0,$ we have~$I_{1-\eta}(h)\to I_1(h)$,~$J_{1-\eta}(h) \to J_1(h)$ and finally, that~$\partial_h I_{1-\eta}(h) \to I_1'(h)$. But from~\eqref{e.I1}-\eqref{e.J1} we know 
		\begin{equation}
			\label{e.I1J1endpoint}
			I_1'(h) = - \frac{4}{(h+2)\sqrt{2h}}\, \quad - J_1(h) + \Bigl( 1+ \frac{h}{2}\Bigr) I_1(h) = -2\sqrt{2h}\,. 
		\end{equation}
		Substituting~\eqref{e.Retaest},~\eqref{e.detaI}-\eqref{e.detaJ}, we obtain 
		\begin{equation}
			\label{e.detaJ_1-eta}
			\partial_\eta J_{1-\eta}(h)
			=
			\sqrt{\frac h2}
			\left(
			\log\frac{32h}{(h+2)\eta}-4
			\right)
			+o(1),
		\end{equation}
		and
		\begin{equation}
			\label{e.endpoint_I_eta_derivative}
			\partial_\eta I_{1-\eta}(h)
			=
			\frac1{\sqrt{2h}}
			\left(
			\log\frac{32h}{(h+2)\eta}
			-4+\frac4{h+2}
			\right)
			+o(1).
		\end{equation}
		Integrating with respect to~$\eta$ yields
		\begin{equation}
			\label{e.endpoint_J_expansion}
			J_{1-\eta}(h)
			=
			J_1(h)
			+\sqrt{\frac h2}\,\eta
			\left(
			\log\frac{32h}{(h+2)\eta}-3
			\right)
			+o(\eta),
		\end{equation}
		and
		\begin{equation}
			\label{e.endpoint_I_expansion}
			I_{1-\eta}(h)
			=
			I_1(h)
			+\frac{\eta}{\sqrt{2h}}
			\left(
			\log\frac{32h}{(h+2)\eta}
			-3+\frac4{h+2}
			\right)
			+o(\eta).
		\end{equation}
		Momentarily we will specialize the preceding estimates to a fixed~$h= h_*$.
		
		\smallskip \noindent We turn to expanding~$h_n(1-\eta)$. For brevity we will often suppress the dependence on~$n=|d-1|$ and write~$h_\eta:= h_n(1-\eta)$. We recall that its limiting value~$h_*=2\cot^2\frac{\pi}{2|d-1|}$. By Lemma~\ref{l.calculus}, we know that~$h_\eta$ and~$h_*$ are defined via 
		\begin{equation}
			\label{e.period}
			I_{1-\eta}(h_\eta)
			=\frac{2\pi}{n}
			=I_1(h_*)\,.
		\end{equation}
		But as~$I_{1-\eta}$ is strictly monotone in~$h$ for each~$\eta\geq 0,$ and since~$I_{1-\eta}$ converges locally uniformly to~$I_1$, we know that~$h_\eta\to h_*$. We must quantify this convergence.

		\noindent Since~$h_\eta\to h_*>0,$ the expansion~\eqref{e.endpoint_I_expansion}, uniform on a compact neighborhood of~$h_*$, yields~$|I_1(h_\eta)-I_1(h_*)|=O_n(\eta|\log\eta|)$. As~$I_1'(h_*)<0$, the mean-value theorem gives~$|h_\eta-h_*|=O_n(\eta|\log\eta|)$. Taylor-expanding~\eqref{e.period} and inserting~\eqref{e.endpoint_I_expansion} gives
		\begin{equation}
			\label{e.linearizeperiod}
			\begin{aligned}
				0={}&I_1'(h_*)(h_\eta-h_*)\\
				&+\frac{\eta}{\sqrt{2h_*}}
				\left(
				\log\frac{32h_*}{(h_*+2)\eta}
				-3+\frac4{h_*+2}
				\right)
				+o_n(\eta).
			\end{aligned}
		\end{equation}
		But by differentiating~\eqref{e.I1}, 
		\begin{equation*}
			-\frac1{\sqrt{2h_*}\,I_1'(h_*)}
			=\frac{h_*+2}{4}
			=\frac12\csc^2\frac{\pi}{2|d-1|}\,. 
		\end{equation*}
		Inserting these computations in~\eqref{e.linearizeperiod} and rearranging yields
		\begin{equation}
			\label{e.endpoint_h_expansion}
			\begin{aligned}
				h_n(1-\eta)
				={}&2\cot^2\beta\\
				&+\frac{\eta}{2}\csc^2\beta
				\left(
				\log\frac{32\cos^2\beta}{\eta}
				-3+2\sin^2\beta
				\right)
				+o_n(\eta)\,. 
			\end{aligned}
		\end{equation}

		\smallskip \noindent With all this preparation, we can finally compute the expansion of the cost of a degree~$d$ optimal defect in multiples of~$|\log \rho|$: we begin by recalling that
		\begin{equation}
			\label{e.gammaformula}
			\gamma_{1\pm n}(1-\eta)
			=
			\pm4\pi n
			+2nJ_{1-\eta}(h_\eta)
			-2\pi h_\eta\,.
		\end{equation}
		We must expand each of the terms~$J_{1-\eta}(h_\eta)$ and~$h_\eta$ about their~$\eta=0$ limits~$J_1(h_*)$ and~$h_*$ respectively. For the former, we compute using the period relation that 
		\begin{equation}
			\label{e.endpoint_stationarity}
			\partial_h J_{1-\eta}(h_\eta)
			=\frac12I_{1-\eta}(h_\eta)
			=\frac{\pi}{n}\,.
		\end{equation}
		Moreover,
		$\partial_h^2J_{1-\eta}=\frac12\partial_hI_{1-\eta}$
		is uniformly bounded near $h_*$.
		Taylor expansion about $h_\eta$ gives
		\begin{equation}
			\label{e.endpoint_J_optimizer_shift}
			J_{1-\eta}(h_\eta)-J_{1-\eta}(h_*)
			=
			\frac{\pi}{n}(h_\eta-h_*)
			+O_n\bigl((h_\eta-h_*)^2\bigr).
		\end{equation}
		Plugging this into~\eqref{e.gammaformula} yields
		\begin{equation}
			\label{e.endpoint_gamma_reduction}
			\begin{aligned}
				&\gamma_{1\pm n}(1-\eta)-\gamma_{1\pm n}(1)\\
				&\qquad=
				2n\bigl(J_{1-\eta}(h_*)-J_1(h_*)\bigr)
				+O_n\bigl((h_\eta-h_*)^2\bigr)\\
				&\qquad=
				2n\bigl(J_{1-\eta}(h_*)-J_1(h_*)\bigr)
				+o_n(\eta).
			\end{aligned}
		\end{equation}
		Inserting~\eqref{e.endpoint_J_expansion} at $h=h_*$, and recalling~$h_*=2\cot^2 \frac{\pi}{2|d-1|}$, we obtain
		\begin{equation}
			\label{e.endpoint_gamma_expansion}
			\begin{aligned}
				\gamma_{1\pm n}(1-\eta)
				={}&\gamma_{1\pm n}(1)\\
				&+2n\cot\beta\,\eta
				\left(
				\log\frac{32\cos^2\beta}{\eta}-3
				\right)
				+o_n(\eta).
			\end{aligned}
		\end{equation}
		It remains to compute the expansion of the degree~$-1$ defect, for which~$n=2$, and so~$\beta=\pi/4$, $\cot\beta=1$,
		and $\cos^2\beta=\frac12$. Inserting these parameter values, we obtain 
		\begin{equation*}
			\gamma_{-1}(\delta)
			=
			16-4\pi
			+4(1-|\delta|)
			\left(
			\log\frac{16}{1-|\delta|}-3
			\right)
			+o(1-|\delta|)\,,
		\end{equation*}
		completing the proof of the corollary. 
	\end{proof}
	\begin{remark}
		\label{r.exceptionalvalues}
		At the exceptional values of~$d$, i.e., when~$|d-1|\leqslant 1,$ 
		\begin{equation*}
			h_1(\delta) \equiv 0,\quad  \gamma_0(\delta) \equiv 0, \quad \gamma_1(\delta) \equiv 2\pi (1-|\delta|) ,\quad  \gamma_2(\delta) \equiv 8\pi\,. 
		\end{equation*}
	\end{remark}
	\section{Corollaries of Theorem~\ref{t.min}}
	\label{s.conseq}
	In this section we discuss several corollaries of the main theorem~\ref{t.min} and of its proof. Some of these concern the case of fixed~$\delta$, while others concern the case~$|\delta|\to 1$. 
	
	\smallskip
	The first corollary concerns the joint limit~$\rho \to 0,|\delta|\to 1$ in the logarithm-rescaled cost~$m_d(\rho,\delta)$, see~\eqref{e.md_def}. We describe this as a quantitative modulus of continuity statement that quantifies the uniform convergence asserted in~\eqref{e.iterated}. For this, thanks to the asymptotic expansions in Corollary~\ref{l.expansion}, we can extend~$\gamma_d$ continuously to its endpoint~$|\delta|=1$. We recall that 
	\begin{equation*}
		\frac12	\gamma_d(1) := \begin{cases}
			0 & d=1\\
			4|d-1| \cot \Bigl( \frac{\pi}{2|d-1|}\Bigr) + 2\pi d, & d\neq 1\,. 
		\end{cases}
	\end{equation*}
	\begin{corollary}
		\label{c.modulusofcontinuity}
		For every~$\rho \in (0,1)$ and~$|\delta|<1$ we have 
		\begin{equation*}
			\bigl| m_d(\rho,\delta) - \gamma_d(1)\bigr|  \leqslant C_0 (1-|\delta|)\log\frac{e}{1-|\delta|} + \frac{C_1}{|\log \rho|}\,,
		\end{equation*}
		where both constants~$C_0,C_1$ are independent of both~$\rho$ and~$\delta$. 
	\end{corollary}
	\begin{proof}
		By Theorem~\ref{t.min},~$|m_d(\rho,\delta)-\gamma_d(\delta)|\leqslant\overline C_d/|\log\rho|$. For~$|\delta|$ sufficiently close to one, Corollary~\ref{l.expansion} and Remark~\ref{r.exceptionalvalues} give~$|\gamma_d(\delta)-\gamma_d(1)|\leqslant C(d)(1-|\delta|)\log\frac{e}{1-|\delta|}$, and we conclude using the triangle inequality. 
	\end{proof}
	We can reformulate the preceding result as a lower bound on just the \textit{divergence energy} of an~$\mathbb{S}^1-$valued map in~$H^1$, whose degree is~$d$. 
	\begin{corollary}
		\label{e.divlowerbound}
		We have,
		\begin{equation*}
			\frac12 \gamma_d(1) \geqslant 	\frac1{|\log \rho|} \inf\Bigl\{ \int_{A_\rho} |\mathrm{div}\, u|^2 \,dx : u \in H^1(A_\rho;\mathbb{S}^1),\ \deg u=d\Bigr\} \geqslant \frac12 \gamma_d(1) - \frac1{2|\log \rho|} \overline{C}_d\,,
		\end{equation*}
		where the constant~$\overline{C}_d$ is defined in~\eqref{e.Cd}.
	\end{corollary}
	\begin{proof}
		For any fixed admissible~$u\in H^1(A_\rho;\mathbb S^1)$ of degree~$d,$ the lower bound of Theorem~\ref{t.min} gives
		\begin{equation*}
			E_\delta(u;A_\rho)\geqslant\gamma_d(\delta)|\log\rho|-\overline C_d\,.
		\end{equation*}
		Sending~$\delta\uparrow1$ at fixed~$u$ gives the claimed lower bound after division by~$2|\log\rho|$ and taking the infimum. For the upper bound, for each~$0\leqslant\delta<1$ the homogeneous minimizer~$U_\delta$ from~\eqref{e.1dprob} is admissible and satisfies
		\begin{equation*}
			(1+\delta)\int_{A_\rho}(\mathrm{div}\,U_\delta)^2\,dx
			\leqslant E_\delta(U_\delta;A_\rho)=\gamma_d(\delta)|\log\rho|\,.
		\end{equation*}
		Taking the infimum over the degree class and sending~$\delta\uparrow1$ proves the upper bound. This argument does not assert attainment at~$\delta=1$.
	\end{proof}
	
	\smallskip \noindent 
	Our next corollary completes the analysis in~\cite{GMS} on the leading order cost of the anisotropic Ginzburg-Landau energy. To make this connection precise, let us recall their setup and notation. Let~$\Omega\subset \R^2$ be a planar, smooth, bounded, simply-connected domain and let~$g:\partial \Omega\to \mathbb{S}^1$  be a fixed boundary datum with~$\deg (g,\partial \Omega) = -D < 0$. For fixed~$\delta \in (-1,1)$ and~$\e>0$ small, the authors of~\cite{GMS} study the~$\e\to0^+$ asymptotics of the energy
	\begin{equation*}
		E_{\e,\delta}(u):=\int_\Omega\biggl\{\frac12\bigl[(1+\delta)(\mathrm{div}\,u)^2+(1-\delta)(\mathrm{curl}\,u)^2\bigr]+\frac1{4\e^2}(1-|u|^2)^2\biggr\}\,dx.
	\end{equation*}
	Following the notation of that paper, let~$H^1_g(\Omega;\R^2)$ denote~$H^1$ maps~$u$ that have Dirichlet trace~$u=g$ on~$\partial \Omega$. Then, 
	\begin{theorem} \label{t.gms}
		We have, for~$\e>0$ sufficiently small, depending only on~$\delta,\Omega$ and~$g$, that 
		\begin{equation} \label{e.GLexpansion}
			\min_{u \in H^1_g(\Omega;\R^2)} E_{\e,\delta}(u) = \frac{D}2 \gamma_{-1}(\delta) |\log \e| + o(|\log \e|)\,. 
		\end{equation}
	\end{theorem}
	\begin{remark}
		The previous result was already proven in~\cite[Theorem 13.1]{GMS} for small~$\delta$, namely,~$|\delta| \leqslant \frac2{D+2}$. 
		Our contribution here is simply to use the explicit structure of~$\gamma_d(\delta)$ to generalize this asymptotic expansion for any fixed~$\delta \in (-1,1)$. 
	\end{remark}
	\begin{proof}
		Thanks to~\cite[Theorem 13.2]{GMS}, we know that
		\begin{equation*}
			\min_{u \in H^1_g(\Omega;\R^2)} E_{\e,\delta}(u) = K(\delta,-D) |\log \e| + o(|\log \e|)\,,
		\end{equation*}
		where
		\begin{equation} \label{e.Kdelta}
			K(\delta,-D) = \min\Bigl\{ \sum_{j=1}^m C_\delta^{d_j} : m\geqslant 1, d_j \in \Z, \sum_{j=1}^m d_j=-D\Bigr\}\,,
		\end{equation}
		and the numbers~$C_\delta^{d_j}$ are defined in~\cite[Eq. (13.8)]{GMS}, and correspond, roughly, to the cost of a defect of degree~$d_j\in\Z$, via an annular problem (we recall the exact definition momentarily). 
		
		As a first step, we claim that
		\begin{equation}\label{e.gms_coefficient}
			C_\delta^d = \frac12 \gamma_d(\delta)\,,
			\qquad d\in\Z\,.
		\end{equation}
		Once this is shown, the expansion~\eqref{e.GLexpansion} follows by combining~\eqref{e.Kdelta} with Lemma~\ref{l.properties}, item (d).

		Thus we focus on the straightforward proof of~\eqref{e.gms_coefficient}. By homothety invariance,
		the definition of~$C_\delta^d$ in~\cite[(13.8)]{GMS} reads
		\begin{equation*}
			C_\delta^d =
			\lim_{\rho\to0^+}\frac1{|\log\rho|}
			\min_{u\in\widetilde{\mathcal H}^{\,d}_{\rho,1,C}}
			\frac12 E_\delta(u;A_\rho)\,,
		\end{equation*}
		where~$\widetilde{\mathcal H}^{\,d}_{\rho,1,C}$ is the
		degree-$d$ generalization of the class introduced
		in~\cite[Eq. (11.33)]{GMS}, namely,
		\begin{multline*}
			\widetilde{\mathcal H}^{\,d}_{\rho,1,C}
			:= \biggl\{u\in H^1(A_\rho;\mathbb S^1):
			\deg(u)=d,\,\\
			u(r,\cdot)\in H^1(\mathbb S^1;\mathbb S^1),\quad
			\int_0^{2\pi}|\partial_\theta u(r,\theta)|^2\,d\theta
			\leqslant 2\pi C^2
			\quad\mbox{for }r\in\{\rho,1\}\biggr\}\,.
		\end{multline*}
		This class is described prior to~\cite[Eq. (13.7)]{GMS}. 
		Crucially, the authors of~\cite{GMS} argue that the limit defining~$C_\delta^d$ is independent
		of the choice of~$C\geqslant |d|$ (a fact we use below in the upper bound).
		
		\medskip \noindent
		\underline{Lower bound:}
		Since every admissible competitor
		in~$\widetilde{\mathcal H}^{\,d}_{\rho,1,C}$ belongs
		to~$H^1(A_\rho;\mathbb S^1)$ and has degree~$d,$ we have
		\begin{equation*}
			\frac1{|\log\rho|}
			\min_{u\in\widetilde{\mathcal H}^{\,d}_{\rho,1,C}}
			\frac12 E_\delta(u;A_\rho)
			\geqslant \frac12 m_d(\rho,\delta)\,.
		\end{equation*}
		Letting~$\rho\to0^+$ and invoking Theorem~\ref{t.min},
		we obtain~$C_\delta^d\geqslant\frac12\gamma_d(\delta)$.
		
		\medskip \noindent
		\underline{Upper bound:}
		Let~$U_\delta$ denote the homogeneous extension to~$A_\rho$
		of a minimizer of the circle problem. Since the minimizer of~\eqref{e.1dprob} is smooth for fixed~$\delta\in(-1,1)$, choosing
		~$C$ sufficiently large, independently of~$\rho,$ ensures
		that~$U_\delta\in\widetilde{\mathcal H}^{\,d}_{\rho,1,C}$.
		Using~$U_\delta$ as a competitor, we obtain
		\begin{align*}
			\frac1{|\log\rho|}
			\min_{u\in\widetilde{\mathcal H}^{\,d}_{\rho,1,C}}
			\frac12 E_\delta(u;A_\rho)
			&\leqslant
			\frac1{2|\log\rho|}E_\delta(U_\delta;A_\rho)\\
			&=\frac12\gamma_d(\delta)\,.
		\end{align*}
		Letting~$\rho\to0^+$ gives
		~$C_\delta^d\leqslant\frac12\gamma_d(\delta),$
		and completes the proof of~\eqref{e.gms_coefficient}.
	\end{proof}
	
	As a final consequence of Theorem~\ref{t.min} we describe an application of our calibration
	argument to the construction of entire solutions of the
	anisotropic Ginzburg--Landau system
	\begin{equation}\label{e.GLsystem}
		\Delta u + \delta \nabla (\mathrm{div}\, u)
		+ \delta \curl^* (\curl u)
		= (|u|^2-1)u \quad \mbox{in } \R^2,
	\end{equation}
	where~$\delta\in(-1,1)$.
	The authors in~\cite{KLS} constructed entire
	solutions of~\eqref{e.GLsystem} of any prescribed \emph{negative}
	degree~$d,$ provided~$|\delta|<\delta_0(d)$ is sufficiently
	small. We contribute to the understanding in~\cite{KLS} by showing that 
	\begin{itemize}
		\item our calibration argument in proving Theorem~\ref{t.min} permits us to dispense with the smallness assumption on~$|\delta|$, and 
		\item characterize the behavior of these solutions at infinity. 
	\end{itemize}
	
	\smallskip \noindent As before, the transformation~$(\delta,u)\mapsto(-\delta,iu)$
	allows us to restrict ourselves to~$\delta\in[0,1)$.
	Following~\cite[(3.2)]{KLS}, we work with the energy
	\begin{equation}\label{e.GLenergy}
		\mathcal E_\delta(u;\Omega)
		:= \int_\Omega \biggl\{
		\frac{1-\delta}{2}|\nabla u|^2
		+\delta(\mathrm{div}\, u)^2+W(u)
		\biggr\}\,dx,
		\qquad W(u):=\frac14(1-|u|^2)^2.
	\end{equation}
	We recall that the elastic part of this energy differs
	from~$\frac12 E_\delta$ by a null Lagrangian, and coincides
	with it on~$\mathbb S^1$-valued maps.
	
	\smallskip \noindent For an integer~$d\leqslant-1,$ setting~$n=1-d,$
	we recall from~\cite[(1.5)]{KLS} the equivariance conditions
	\begin{equation}\label{e.equivariance}
		u(e^{i\pi/n}z)=-e^{i\pi/n}u(z),
		\qquad
		u(\overline z)=\pm\overline{u(z)}.
	\end{equation}
	Following the notation in~\cite{KLS}, we refer to maps
	satisfying~\eqref{e.equivariance} as
	$\mu_d^\pm$-equivariant maps, as they satisfy the symmetry constraints imposed in that paper. 
	At the heart of the construction in~\cite{KLS} is the observation that any map~$u$ satisfying the first constraint
	in~\eqref{e.equivariance}, satisfies
	\begin{equation}\label{e.degreecongruence}
		\deg(u;\partial B_r)\in d+2(1-d)\Z\,,
	\end{equation}
	on any circle~$\partial B_r$ on which~$u$ does not vanish.

	\begin{theorem}\label{t.entire}
		For every integer~$d\leqslant-1$ and
		$\delta\in(-1,1),$ there exist smooth,
		$\mu_d^\pm$-equivariant entire solutions~$u^\pm$
		of~\eqref{e.GLsystem}, locally minimizing
		$\mathcal E_\delta$ with respect to perturbations
		in their respective equivariance classes, satisfying
		\begin{equation}\label{e.entiredegree}
			\lim_{|x|\to\infty}|u^\pm(x)|=1,
			\qquad
			\deg(u^\pm;\partial B_R)=d
			\quad\mbox{for }R\gg1\,,
		\end{equation}
		Furthermore, these solutions satisfy
		\begin{equation}\label{e.entiregrowth}
			\mathcal E_\delta(u^\pm;B_R)
			=\frac12\gamma_d(\delta)\log R
			+O_{\delta,d}(1)
			\quad\mbox{as }R\to\infty\,.
		\end{equation}
		There exist minimizers~$U_{\delta,d}^\pm$ of the one-dimensional variational problem~\eqref{e.1dprob},
		such that 
		\begin{equation}\label{e.entireblowdown}
			u^\pm(R\,\cdot)\longrightarrow U_{\delta,d}^\pm
			\quad\mbox{strongly in }
			H^1_{\rm loc}(\R^2\setminus\{0\};\R^2)
			\quad\mbox{as }R\to\infty\,,
		\end{equation}
		where we identify~$U_{\delta,d}^\pm$ with their
		homogeneous extensions to~$\R^2\setminus\{0\}$.
		Finally,
		\begin{equation}\label{e.entirepotential}
			\int_{\R^2}(1-|u^\pm|^2)^2\,dx
			=\gamma_d(\delta)\,. 
		\end{equation}
	\end{theorem}
	
	The proof of the theorem relies on two observations.
	First, our characterization of the minimizers for~$\gamma_d(\delta)$,
	and the dependence of~$\gamma_d(\delta)$ on~$d$
	allow us to explicitly identify the minimum energy
	of the equivariant circle problem introduced
	in~\cite[(3.3)]{KLS}: we do this in Lemma~\ref{l.equivariantcircle} below. 
	Second, the calibration lower bound from Section~\ref{s.proof} can be adapted to maps that are not~$\mathbb{S}^1$ valued, with an error term controlled by the potential energy. 
	
	\smallskip \noindent 
	In order to state the first lemma, we recall from~\cite[Section~3]{KLS} the notation
	\begin{equation} \label{e.H1equi}
		C_{\delta,d}^\pm
		:= \min_{u\in H^1_{\rm equ}(\mathbb S^1;\mathbb S^1)}
		\int_0^{2\pi}
		\biggl\{
		\frac{1-\delta}{2}|u'|^2
		+\delta(u'\cdot e_\theta)^2
		\biggr\}\,d\theta,
	\end{equation}
	where~$H^1_{\rm equ}(\mathbb S^1;\mathbb S^1)$
	denotes the class of~$\mu_d^\pm$-equivariant
	$\mathbb S^1$-valued maps on the circle.

	\begin{lemma}\label{l.equivariantcircle}
		For every~$d\leqslant-1$ and~$\delta\in(-1,1),$
		the constants~$C_{\delta,d}^\pm$ satisfy
		\begin{equation}\label{e.KLScoefficient}
			C_{\delta,d}^+=C_{\delta,d}^-
			=\frac12\gamma_d(\delta)\,.
		\end{equation}
		Moreover, every minimizer of~\eqref{e.H1equi} has degree~$d$.
	\end{lemma}
	\begin{proof}
		As before, it suffices to consider~$\delta\geqslant0$. Let~$u \in H^1_{\mathrm{equ}}(\mathbb{S}^1;\mathbb{S}^1)$,  belong to this class, and set~$D:=\deg(u)$.
		Writing~$u(\theta)=e^{i(\theta+\psi(\theta))},$
		we know that
		\begin{equation} \label{e.lowerboundKLS}
			\int_0^{2\pi}
			\biggl\{
			\frac{1-\delta}{2}|u'|^2
			+\delta(u'\cdot e_\theta)^2
			\biggr\}\,d\theta\\
			=\frac12\int_0^{2\pi}
			a_\delta(\psi)(1+\psi')^2\,d\theta
			\geqslant\frac12\gamma_D(\delta).
		\end{equation}
		As~$u$ satisfies the symmetry condition in~\eqref{e.equivariance}, we know from~\eqref{e.degreecongruence} that
		$D\in d+2(1-d)\Z.$ 
		
		\smallskip \noindent We claim that
		\begin{equation}\label{e.degreegap}
			\gamma_D(\delta)>\gamma_d(\delta)
			\quad\mbox{if }D\neq d,\quad
			D\in d+2(1-d)\Z.
		\end{equation}
		We split the reasoning in two cases. If~$D<d$, then~$D = d+2(1-d)\ell$ for some~$\ell < 0$. Since~$d$ and~$2(1-d)\ell$ have the same sign, we know by the strict superadditivity inequality~\eqref{e.strictsuperlinearity}, that
		\begin{equation*}
			\gamma_D (\delta) > \gamma_d(\delta) + \gamma_{2(1-d)\ell}(\delta) > \gamma_d(\delta)\,,
		\end{equation*}
		as~$\gamma_{2(1-d)\ell}(\delta) > 0$. On the other hand, if~$D>d,$ then, as~$n= |d-1| = 1-d$, we know that for some~$k \in \Z,$  
		\begin{equation*}
			D = d+ 2(1-d) k = d + 2n k\,.
		\end{equation*}
		But~$D>d$ implies~$k\geqslant1$, so~$D\geqslant d+2n=1+n$.
		Since~$\gamma_1>0$ for~$|\delta|<1$, strict superadditivity implies that~$\gamma_D(\delta)$ is strictly increasing on the positive integers. By this monotonicity and the recursion relation in Lemma~\ref{l.properties},
		\begin{equation*}
			\gamma_D(\delta)\geqslant\gamma_{1+n}(\delta)
			=\gamma_{1-n}(\delta)+8\pi n
			>\gamma_d(\delta)\,. 
		\end{equation*}
		This proves~\eqref{e.degreegap}. Inserting this bound in~\eqref{e.lowerboundKLS} proves the lower bound
		\begin{equation*}
			C_{\delta,d}^\pm\geqslant\frac12\gamma_d(\delta)\,. 
		\end{equation*}
		
		\smallskip \noindent To prove the reverse inequality, recall from Remark~\ref{r.circleequivariance} that when~$d\leqslant -1$, a minimizer realizing~$\gamma_d(\delta)$ defined in~\eqref{e.1dprob},  for a suitable choice of phase, can be arranged to be~$\mu_d^{\pm}$-equivariant. 
		Using these maps as competitors completes the
		proof of the reverse assertion, completing the proof of the identity~\eqref{e.KLScoefficient}. Finally, the proof that every minimizer of~\eqref{e.H1equi} has degree~$d$ follows from~\eqref{e.degreegap}.
	\end{proof}
	
	\noindent Our next lemma provides a lower bound on the energy~$\mathcal{E}_\delta$ on annuli, for a map~$u$ whose modulus is bounded away from zero and has degree~$D$. 
	\begin{lemma}[Calibration when~$u$ is not~$\mathbb{S}^1$-valued]
		\label{l.softcalibration}
		Fix~$\delta\in[0,1),$ an integer~$D\neq1,$ and radii~$1\leqslant r<R$ and suppose that~$u\in C^1(\overline{B_R\setminus B_r};\R^2)$
		satisfies
		\begin{equation*}
			\frac12\leqslant |u|\leqslant M,\qquad
			\deg(u;\partial B_r)=D\,,
		\end{equation*}
		for some~$M \geqslant 1$. Suppose that in the Euler coordinates~$s=-\log|x|$, we write
		\begin{equation*}
			u=mv,\qquad m=|u|,\qquad
			v=e^{i(\theta+\psi(s,\theta))},
		\end{equation*}
		for a lifting~$\psi$ satisfying	
		\begin{equation}\label{e.usualcondition}
			\psi(s,\theta+2\pi)
			=\psi(s,\theta)+2\pi(D-1)\, \quad \mbox{ for } a.e. s \in [-\log R, -\log r]\,. 
		\end{equation}
		Defining the vector field
		\begin{equation*}
			A_D(s,\theta)
			:=\bigl(0,(1+f_D(\psi (s,\theta)))v^\perp(s,\theta)\bigr)\,,
		\end{equation*}
		where~$f_D$ is the function appearing in the
		calibration for degree~$D$ (see~\eqref{e.fdef}). 
		Even though~$\psi$ is only defined up to an integer multiple of~$2\pi$, by the~$\pi$-periodicity of~$f_D$,
		the quantity~$A_D$ is well-defined and independent of the choice of the lifting~$\psi$. 
		Then there exists~$C=C(\delta,D,M)$ such that
		\begin{align}\label{e.softcalibration}
			\mathcal E_\delta(u;B_R\setminus B_r)
			&	\geqslant
			\frac12\gamma_D(\delta)\log\frac Rr\\ \notag
			&+\frac{1-\delta}{4}
			\int_{-\log R}^{-\log r}\int_0^{2\pi}
			\bigl| D_{(s,\theta)} u - A_D(s,\theta)|^2 \,d\theta\,ds
			+\frac12\int_{B_R\setminus B_r}W(u)\,dx-C,
		\end{align}
		where~$D_{(s,\theta)}u:=(\partial_su,\partial_\theta u).$
	\end{lemma}
	
	\begin{proof}
		Throughout the proof, we write~$\mathcal C:=
		(-\log R,-\log r)\times(0,2\pi)$ and suppress
		the dependence of~$A_D$ on~$(s,\theta)$.
		We also let~$C$ denote a generic constant
		depending only on~$\delta,D$ and~$M$.
		
		\smallskip \noindent We first note that, in the Euler coordinates,
		we may rewrite the energy~\eqref{e.GLenergy} as
		\begin{equation} \label{e.energydecomposition}
			\mathcal E_\delta(u;B_R\setminus B_r)
			=\int_{\mathcal C}
			\mathcal Q_\delta(D_{(s,\theta)}u)\,ds\,d\theta
			+\int_{B_R\setminus B_r}W(u)\,dx,
		\end{equation}
		where~$\mathcal Q_\delta$ is the quadratic form defined (we suppress the dependence on~$\theta$) via
		\begin{equation*}
			\mathcal Q_\delta(X,Y)
			:=\frac{1-\delta}{2}(|X|^2+|Y|^2)
			+\delta(-X\cdot e_r+Y\cdot e_\theta)^2.
		\end{equation*}
		In particular, since~$\delta\in[0,1),$ we have
		\begin{equation}\label{e.Qcoercive}
			\mathcal Q_\delta(X,Y)
			\geqslant\frac{1-\delta}{2}(|X|^2+|Y|^2).
		\end{equation}
		Expanding the quadratic form~$\mathcal Q_\delta$
		about~$A_D$, 
		\begin{equation}\label{e.softquadratic}
			\mathcal Q_\delta(D_{(s,\theta)}u)
			=\mathcal Q_\delta(A_D)
			+D\mathcal Q_\delta(A_D)\cdot
			(D_{(s,\theta)}u-A_D)
			+\mathcal Q_\delta(D_{(s,\theta)}u-A_D).
		\end{equation}
		As~$v=e^{i(\theta+\psi(s,\theta))},$
		we have
		\begin{equation*}
			D_{(s,\theta)}v
			=\bigl(\partial_s\psi\,v^\perp,
			(1+\partial_\theta\psi)v^\perp\bigr).
		\end{equation*}
		By the Legendre-Fenchel identity
		\eqref{e.completesquares}, 
		\begin{equation} \label{e.LFD-KLS}
			\mathcal Q_\delta(A_D)
			+D\mathcal Q_\delta(A_D)\cdot
			(D_{(s,\theta)}v-A_D)\\
			=\frac12\bigl\{
			G_D'(\psi)\partial_s\psi
			+Q_D(\psi)\partial_\theta\psi-h
			\bigr\},
		\end{equation}
		where~$h=h_{|D-1|}(\delta)$ and~$G_D,Q_D$ are the calibration functions for degree~$D$.
		\noindent	Let us carefully note that the left-hand side of~\eqref{e.LFD-KLS} and the right-hand side of~\eqref{e.softquadratic} differ in~$D_{(s,\theta)} v$ in place of~$D_{(s,\theta)} u$. As~$v$ is~$\mathbb{S}^1$-valued, integrating~\eqref{e.LFD-KLS}, and arguing
		as in the proof of Theorem~\ref{t.min},  we obtain
		\begin{multline*}
			\int_{\mathcal C}\bigl\{
			\mathcal Q_\delta(A_D)
			+D\mathcal Q_\delta(A_D)\cdot
			(D_{(s,\theta)}v-A_D)
			\bigr\}\,ds\,d\theta\\
			=\frac12\gamma_D(\delta)\log\frac Rr
			+\frac12\int_0^{2\pi}
			\biggl[
			G_D(\psi(s,\theta))
			\biggr]_{s=-\log R}^{s=-\log r}\,d\theta
			\geqslant\frac12\gamma_D(\delta)
			\log\frac Rr-C\,,
		\end{multline*}
		where, in the last line, we used the boundedness
		of~$G_D$.
		
		\smallskip 
		\noindent	We must quantify the price paid in replacing~$u$ by~$v$, and will do so using the potential energy. Since~$u=mv,$ we have~$u-v=(m-1)v.$
		Consequently, setting~$	P:=D\mathcal Q_\delta(A_D),$
		and integrating~\eqref{e.softquadratic}, we find that
		\begin{multline}\label{e.softintermediate}
			\int_{\mathcal C}
			\mathcal Q_\delta(D_{(s,\theta)}u)\,ds\,d\theta
			\geqslant
			\frac12\gamma_D(\delta)\log\frac Rr-C\\
			+\int_{\mathcal C}
			\mathcal Q_\delta(D_{(s,\theta)}u-A_D)
			\,ds\,d\theta
			+\int_{\mathcal C}
			P\cdot D_{(s,\theta)}((m-1)v)\,ds\,d\theta.
		\end{multline}
		We must estimate the last term in
		\eqref{e.softintermediate} by the potential energy, and for this goal we need some preliminary bounds. Since~$f_D$ and~$f_D'$ are bounded, we have
		\begin{equation*}
			|P|\leqslant C,\qquad
			|D_{(s,\theta)}P|
			\leqslant C(1+|D_{(s,\theta)}\psi|)
			\leqslant C(1+|D_{(s,\theta)}v|).
		\end{equation*}
		Moreover, as~$u=mv$ and~$|v|=1,$ we know that
		\begin{equation*}
			|D_{(s,\theta)}u|^2
			=|D_{(s,\theta)}m|^2
			+m^2|D_{(s,\theta)}v|^2.
		\end{equation*}
		But since~$m\geqslant1/2$, and~$A_D$ is bounded, we know
		\begin{equation*}
			|D_{(s,\theta)}v|
			\leqslant2|D_{(s,\theta)}u|
			\leqslant2|D_{(s,\theta)}u-A_D|+C.
		\end{equation*}
		Writing~$P=(P_1,P_2)$ with~$P_1,P_2\in\R^2$
		and integrating by parts on the last term in~\eqref{e.softintermediate}, we obtain
		\begin{multline*}
			\int_{\mathcal C}
			P\cdot D_{(s,\theta)}((m-1)v)\,ds\,d\theta\\
			=\int_0^{2\pi}
			\biggl[P_1\cdot(m-1)v
			\biggr]_{s=-\log R}^{s=-\log r}\,d\theta
			-\int_{\mathcal C}
			(\partial_sP_1+\partial_\theta P_2)
			\cdot(m-1)v\,ds\,d\theta,
		\end{multline*}
		where we used the periodicity of~$P$ and~$(m-1)v$
		in the angular variable.
		Using the preceding estimates on~$P$ and
		$D_{(s,\theta)}v,$ together with the fact that
		$1/2\leqslant m\leqslant M,$ we find that
		\begin{align*}
			&	\biggl|\int_{\mathcal C}
			P\cdot D_{(s,\theta)}((m-1)v)\,ds\,d\theta
			\biggr|\\
			&\qquad \qquad 	\leqslant C+C\int_{\mathcal C}
			|m-1|\bigl(1+|D_{(s,\theta)}u-A_D|\bigr)
			\,ds\,d\theta\\
			&\qquad \qquad 		\leqslant C+
			\frac{1-\delta}{4}
			\int_{\mathcal C}
			|D_{(s,\theta)}u-A_D|^2\,ds\,d\theta
			+C\int_{\mathcal C}
			(|m-1|+|m-1|^2)\,ds\,d\theta\,,
		\end{align*}
		where in the last line, we used Young's inequality.
		Inserting this estimate with~\eqref{e.energydecomposition},~\eqref{e.Qcoercive}
		and~\eqref{e.softintermediate}, we obtain
		\begin{multline}\label{e.softintermediate2}
			\mathcal E_\delta(u;B_R\setminus B_r)
			\geqslant
			\frac12\gamma_D(\delta)\log\frac Rr
			+\frac{1-\delta}{4}
			\int_{\mathcal C}
			|D_{(s,\theta)}u-A_D|^2\,ds\,d\theta
			+\int_{B_R\setminus B_r}W(u)\,dx\\
			-C-C\int_{\mathcal C}
			(|m-1|+|m-1|^2)\,ds\,d\theta.
		\end{multline}
		Finally, as~$m\geqslant1/2$, we can estimate
		\begin{equation*}
			|m-1|+|m-1|^2
			=|m-1|(1+|m-1|)
			\leqslant |m-1|(1+m)
			=|1-m^2|.
		\end{equation*}
		Thus, reverting to Cartesian coordinates, and using Cauchy-Schwarz, we obtain
		\begin{align*}
			\int_{\mathcal C}
			(|m-1|+|m-1|^2)\,ds\,d\theta
			&\leqslant
			\int_{B_R\setminus B_r}
			\frac{|1-|u|^2|}{|x|^2}\,dx\\
			&\leqslant
			\biggl(\int_{B_R\setminus B_r}
			(1-|u|^2)^2\,dx\biggr)^{1/2}
			\biggl(\int_{\R^2\setminus B_r}
			\frac{dx}{|x|^4}\biggr)^{1/2}\\
			&	=\frac{2\sqrt{\pi}}r
			\biggl(\int_{B_R\setminus B_r}W(u)\,dx\biggr)^{1/2}\,.
		\end{align*}
		Therefore, once again by Young's inequality, 
		\begin{equation*}
			C\int_{\mathcal C}
			(|m-1|+|m-1|^2)\,ds\,d\theta
			\leqslant\frac12\int_{B_R\setminus B_r}W(u)\,dx
			+\frac{2\pi C^2}{r^2}.
		\end{equation*}
		Inserting this estimate into~\eqref{e.softintermediate2}
		and recalling that~$r\geqslant1,$ we obtain the desired
		estimate~\eqref{e.softcalibration}.
	\end{proof}
	Finally we are ready for the proof of Theorem~\ref{t.entire}. 
	
	\begin{proof}[Proof of Theorem~\ref{t.entire}]
		As before, it suffices to consider the case
		$\delta\in[0,1).$
		Throughout the proof, we suppress the superscript~$\pm$ in the~$\mu_d^{\pm}$-equivariance, since our arguments apply to each of them. We also let~$C$ denote a generic constant
		depending only on~$\delta$ and~$d$.
		We divide the proof into three steps. The overall structure of the proof is very close to the analysis in~\cite{KLS}, with the only difference being, that we obtain our lower bound using the calibration argument in the previous lemma, rather than by restricting the value of~$\delta$. 
		
		\smallskip\noindent
		\underline{Step 1. Construction and Proof of~\eqref{e.entiredegree}}
		
		\smallskip \noindent
		We follow the construction in the proof of
		\cite[Proposition~3.1]{KLS}.
		For each~$R>1,$ let~$u_R$ minimize
		$\mathcal E_\delta(\cdot;B_R)$ in the class
		of~$\mu_d^\pm$-equivariant maps with boundary
		condition~$\zeta$ on~$\partial B_R,$ where
		$\zeta$ is a minimizer of the corresponding problem in~\eqref{e.H1equi}.
		Testing the anisotropic Ginzburg-Landau energy~\eqref{e.GLenergy} with the competitor
		\begin{equation*}
			\widetilde u(r,\theta)
			:=\min\{r,1\}\zeta(\theta),
		\end{equation*}
		yields
		\begin{equation}\label{e.entireupper}
			\mathcal E_\delta(u_R;B_R)
			\leqslant\frac12\gamma_d(\delta)\log R+C\,.
		\end{equation}
		By the Pohozaev estimate in
		\cite[(3.4)]{KLS}
		and Lemma~\ref{l.equivariantcircle}, we have
		\begin{equation}\label{e.uniformpotential}
			2\int_{B_R}W(u_R)\,dx
			\leqslant C_{\delta,d}^\pm
			=\frac12\gamma_d(\delta)\,. 
		\end{equation}
		Also, by the proof of
		\cite[Proposition~3.1]{KLS}, the maps~$u_R$
		satisfy the uniform interior estimates
	\begin{equation}\label{e.uniforminterior}
		\|u_R\|_{C^{2,\alpha}(B_{R-3})}
		\leqslant C\,,
	\end{equation}
	for some~$\alpha\in(0,1)$ and a constant~$C$
	that does not depend on~$R$.
		Consequently, upon passing to a subsequence,
		$u_R\to u$ in~$C^1_{\rm loc}(\R^2;\R^2),$
		where~$u$ is a smooth, locally minimizing,
		$\mu_d^\pm$-equivariant entire solution
		of~\eqref{e.GLsystem} satisfying
		\begin{equation*}
			\int_{\R^2}W(u)\,dx<\infty,\qquad
			|u(x)|\longrightarrow1
			\quad\mbox{as }|x|\to\infty.
		\end{equation*}
		We must compute the degree of the limiting map~$u$.
		
		\smallskip \noindent We proceed to do this by a bad balls argument, as in~\cite{KLS}. By the estimates
		\eqref{e.uniformpotential}
		and~\eqref{e.uniforminterior}, we know that
		\begin{equation*}
			S_R:=\{x\in B_{R-4}:|u_R(x)|\leqslant1/2\}\,,
		\end{equation*}
		can be covered by a bounded number of discs
		of fixed radius, independently of~$R$.
		Indeed, by~\eqref{e.uniforminterior},
		there exists~$r_0\in(0,1),$ depending only
		on~$\delta$ and~$d,$ such that
		\begin{equation*}
			x\in S_R\implies
			|u_R|\leqslant3/4
			\quad\mbox{in }B_{r_0}(x).
		\end{equation*}
		Consequently, for every~$x\in S_R,$
		\begin{equation*}
			\int_{B_{r_0}(x)}W(u_R)\,dx
			\geqslant\frac{\pi r_0^2}{4}
			\biggl(1-\frac9{16}\biggr)^2.
		\end{equation*}
		Thus, by~\eqref{e.uniformpotential}, any collection
		of mutually disjoint discs of radius~$r_0$
		centered at points of~$S_R$ has cardinality
		bounded by some~$N=N(\delta,d)$.

		\noindent Choose a maximal collection of such mutually disjoint discs~$B_{r_0}(x_\ell)$, with centers in~$S_R$. Precisely, by maximality each point of~$S_R$ lies at distance at most~$2r_0$ from some~$x_\ell$. In particular~$\bigcup_{\ell=1}^{N} B_{2r_0}(x_\ell)$ cover~$S_R$. Their radial projections are contained in intervals of length at most~$4r_0$. Let~$I_R$ be the union of these projected closed intervals intersected with~$(1,R-4)$. Then~$|I_R|\leqslant4Nr_0$.

		\noindent The complement~$(1,R-4)\setminus I_R$ consists of at most~$N+1$
		disjoint radial intervals~$(a_j,b_j)\subset(1,R-4)$
		such that~$|u_R|\geqslant1/2$ on the annuli
		$B_{b_j}\setminus \overline{B_{a_j}}$.
		By construction, the  ``bad'' set~$I_R$ has length at most~$4Nr_0$.
		Since~$r\geqslant1,$ we have
		\begin{multline}\label{e.goodlength}
			\sum_j\log\frac{b_j}{a_j}
			=\sum_j\int_{a_j}^{b_j}\frac{dr}r
			=\log(R-4)-\int_{I_R}\frac{dr}r\\
			\geqslant\log(R-4)-|I_R|
			\geqslant\log R-C\,,
		\end{multline}
		where~$C$ is independent of~$R$.
		
		\noindent	On each such annulus, the degree~$D_j$ of~$u_R$
		is well-defined and, by equivariance, satisfies
		\begin{equation*}
			D_j\in d+2(1-d)\Z\,.
		\end{equation*}
		
		\smallskip \noindent We first show that~$|D_j|$ is bounded independently
		of~$R$ and~$j$. To this end, setting
		\begin{equation*}
			w_R := \frac{u_R}{\max\{|u_R|,1/2\}},
		\end{equation*}
		we note that~$w_R$ is~$\mathbb S^1$-valued outside~$S_R,$
		and consequently~$\det\nabla w_R=0$ a.e. in
		$B_{R-4}\setminus S_R$. Moreover, as~$w_R=2u_R$
		in~$S_R,$ we have~$\det\nabla w_R=4\det\nabla u_R$
		a.e. in~$S_R$.
		Thus, for any~$r\in(a_j,b_j),$ by the degree formula
		we have
		\begin{align*}
			\pi |D_j|
			&=\biggl|\int_{B_r}\det\nabla w_R\,dx\biggr|\\
			&\leqslant 4\int_{S_R}|\det\nabla u_R|\,dx\\
			&\leqslant 2\|\nabla u_R\|_{L^\infty(B_{R-4})}^2
			|S_R|
			\leqslant C(\delta,d)\,,
		\end{align*}
		where, in the last line, we used~\eqref{e.uniforminterior}
		and the fact that~$|S_R|$ is bounded independently
		of~$R$, thanks to~\eqref{e.uniformpotential} together with Chebyshev's inequality.
		
		\smallskip\noindent
		Consequently, the degrees~$D_j$ belong to a finite
		subset of~$d+2(1-d)\Z$, independent of~$R$.
		Thus, by Lemma~\ref{l.softcalibration},
		\eqref{e.uniforminterior} and~\eqref{e.degreegap},
		there exist~$\kappa>0$ and~$C<\infty,$ depending
		only on~$\delta$ and~$d,$ such that
		\begin{equation}\label{e.annulargap}
			\mathcal E_\delta(u_R;B_{b_j}\setminus B_{a_j})
			\geqslant
			\biggl\{\frac12\gamma_d(\delta)
			+\kappa\boldsymbol{1}_{\{D_j\neq d\}}\biggr\}
			\log\frac{b_j}{a_j}-C\,.
		\end{equation}	
		Naturally, we may take
		\begin{equation*}
			\kappa=\frac12\min_{\substack{D\in d+2(1-d)\Z\\D\neq d}}
			\bigl(\gamma_D(\delta)-\gamma_d(\delta)\bigr)>0\,,
		\end{equation*}
		where positivity follows from~\eqref{e.degreegap}.
		Summing~\eqref{e.annulargap} over~$j,$ recalling
		that the number of  good annuli is bounded
		independently of~$R,$ and using
		\eqref{e.goodlength}, we obtain
		\begin{equation*}
			\mathcal E_\delta(u_R;B_R)
			\geqslant\frac12\gamma_d(\delta)\log R
			+\kappa\sum_{j:D_j\neq d}
			\log\frac{b_j}{a_j}-C.
		\end{equation*}
		Combining this lower bound
		with the upper bound in~\eqref{e.entireupper}, we deduce the uniform bound
		\begin{equation}\label{e.wrongdegree}
			\sum_{j:D_j\neq d}\log\frac{b_j}{a_j}
			\leqslant C\,.
		\end{equation}
		
		\noindent 	Now, since~$|u(x)|\to1$ as~$|x|\to\infty,$
		there exists~$R_0\gg1$ such that
		$|u|\geqslant3/4$ in~$\R^2\setminus B_{R_0}.$
		Let~$d_\infty$ denote the degree of~$u$ at
		infinity.
		For any fixed~$L>R_0,$ the local uniform
		convergence of~$u_R$ to~$u$ entails, for~$R$
		sufficiently large, that
		\begin{equation*}
			|u_R|\geqslant1/2
			\quad\mbox{in }B_L\setminus B_{R_0},
			\qquad
			\deg(u_R;\partial B_r)=d_\infty
			\quad\forall r\in[R_0,L].
		\end{equation*}
		But, if, by way of contradiction~$d_\infty\neq d,$ every radial interval
		$(a_j,b_j)$ intersecting~$(R_0,L)$ has
		$D_j\neq d$. Thus, by telescoping over these radii, we know
		\begin{equation*}
			\log\frac L{R_0}
			\leqslant
			\sum_{j:D_j\neq d}\log\frac{b_j}{a_j}+C
			\leqslant C,
		\end{equation*}
		where in the last inequality, we used
		\eqref{e.wrongdegree}.
		As~$L$ is arbitrary, we obtain a contradiction.
		Thus~$d_\infty=d,$ proving~\eqref{e.entiredegree}.
		
		\smallskip\noindent
		\smallskip\noindent
		\underline{Step 2. Energy expansion and proof of~\eqref{e.entiregrowth}-\eqref{e.entireblowdown}.}
		We first establish matching upper and lower bounds
		on the energy of~$u$ in~$B_r$.
		
		\smallskip\noindent
		\emph{Upper bound.}
		Fix~$1\leqslant r<R-4.$ Recalling the collection
		of good annuli constructed in Step~1, we note
		that, by~\eqref{e.goodlength},
		\begin{equation*}
			\sum_{j:b_j>r}
			\log\frac{b_j}{\max\{a_j,r\}}
			\geqslant
			\sum_j\log\frac{b_j}{a_j}-\log r
			\geqslant\log\frac Rr-C.
		\end{equation*}
		Applying Lemma~\ref{l.softcalibration} on each of the
		annuli~$B_{b_j}\setminus B_{\max\{a_j,r\}},$
		and repeating the arguments yielding~\eqref{e.annulargap}, we obtain
		\begin{align*}
			\mathcal E_\delta(u_R;B_R\setminus B_r)
			&\geqslant
			\frac12\gamma_d(\delta)
			\sum_{j:b_j>r}
			\log\frac{b_j}{\max\{a_j,r\}}-C\\
			&\geqslant
			\frac12\gamma_d(\delta)\log\frac Rr-C\,,
		\end{align*}
		where in the last step we inserted the previous display and used that the number of good annuli
		is bounded independently of~$R$.
		Combining this lower bound with the upper
		bound~\eqref{e.entireupper}, we find that
		\begin{align*}
			\mathcal E_\delta(u_R;B_r)
			&=\mathcal E_\delta(u_R;B_R)
			-\mathcal E_\delta(u_R;B_R\setminus B_r)\\
			&\leqslant
			\frac12\gamma_d(\delta)\log R
			-\frac12\gamma_d(\delta)\log\frac Rr+C\\
			&=\frac12\gamma_d(\delta)\log r+C\,.
		\end{align*}
		Finally, keeping~$r$ fixed and letting~$R\to\infty,$
		by the local~$C^1$-convergence of~$u_R$ to~$u,$
		we obtain
		\begin{equation}\label{e.entireupperlimit}
			\mathcal E_\delta(u;B_r)
			\leqslant\frac12\gamma_d(\delta)\log r+C\,,
			\qquad r\geqslant1\,,
		\end{equation}
		where as always,~$u$ can either be~$u^{\pm}$. 
		
		\smallskip\noindent
		\emph{Lower bound.}
		For fixed~$r\geqslant1$ and~$R>r+4$, applying the lower bound~\eqref{e.annulargap} on the same collection of good annuli that radially project to the interval~$(1,r)$, and using the uniform bounds on~$|I_R|$ and the degrees~$D_j$, we obtain that 
		\begin{equation*}
			\sum_{j:a_j<r}\log\frac{\min\{b_j,r\}}{a_j}\geqslant\log r-C \implies 	\mathcal E_\delta(u_R;B_r)\geqslant\tfrac12\gamma_d(\delta)\log r-C\,.
		\end{equation*}
		Sending~$R\to\infty$ with~$r$ fixed yields the matching lower bound, with~$C=C(\delta,d)$ independent of~$r$. Combining the preceding lower bound
		with~\eqref{e.entireupperlimit}, we obtain
		\begin{equation*}
			\mathcal E_\delta(u;B_r)
			=\frac12\gamma_d(\delta)\log r+O(1)
			\qquad\mbox{as }r\to\infty,
		\end{equation*}
		proving~\eqref{e.entiregrowth}.
		
		\smallskip 
		We turn to proving~\eqref{e.entireblowdown}, and begin by
		recalling that~$R_0\geqslant1$ was fixed in Step~1 so that~$|u|\geqslant3/4$ and~$\deg(u;\partial B_r)=d$ for~$r\geqslant R_0$.
		Using the lower bound in~\eqref{e.softcalibration},
		together with the upper bound in~\eqref{e.entireupperlimit},
		we obtain, for every~$R>R_0,$
		\begin{align*}
			\frac12\gamma_d(\delta)\log\frac{R}{R_0}+C
			&\geqslant
			\mathcal E_\delta(u;B_R\setminus B_{R_0})\\
			&\geqslant
			\frac12\gamma_d(\delta)\log\frac{R}{R_0}\\
			&\qquad+
			\frac{1-\delta}{4}
			\int_{-\log R}^{-\log R_0}\int_0^{2\pi}
			\bigl|D_{(s,\theta)}u-A_d(s,\theta)\bigr|^2
			\,d\theta\,ds\\
			&\qquad+
			\frac12\int_{B_R\setminus B_{R_0}}W(u)\,dx-C.
		\end{align*}
		Cancelling the logarithmic terms, using the
		nonnegativity of~$W,$ and sending~$R\to\infty$
		with~$R_0$ fixed, we obtain
		\begin{equation}\label{e.finitedefect}
			\int_{-\infty}^{-\log R_0}\int_0^{2\pi}
			\bigl|D_{(s,\theta)}u-A_d(s,\theta)\bigr|^2
			\,d\theta\,ds<\infty.
		\end{equation}
		Writing~$u=mv,$ with~$v=e^{i(\theta+\psi(s,\theta))}$ for a smooth lifting~$\psi$ on the simply connected strip~$(-\infty,-\log R_0)\times\R$ that satisfies the usual periodicity-type condition~\eqref{e.usualcondition} (with~$D=d$),
		and inserting the definition of~$A_d$ from Lemma~\ref{l.softcalibration},
		we find that
		\begin{equation*}
			|D_{(s,\theta)}u-A_d|^2
			=|D_{(s,\theta)}m|^2
			+m^2|\partial_s\psi|^2
			+\bigl|m(1+\partial_\theta\psi)
			-(1+f_d(\psi))\bigr|^2.
		\end{equation*}
		By the triangle inequality,
		\begin{equation*}
			|\partial_\theta\psi-f_d(\psi)|
			\leqslant2\bigl|m(1+\partial_\theta\psi)
			-(1+f_d(\psi))\bigr|
			+C|m-1|\,. 
		\end{equation*}
		\begin{equation*}
			\int_{-\infty}^{-\log R_0}\int_0^{2\pi}
			|m-1|^2\,d\theta\,ds
			=\int_{\R^2\setminus B_{R_0}}
			\frac{(1-|u|)^2}{|x|^2}\,dx
			\leqslant\frac4{R_0^2}
			\int_{\R^2}W(u)\,dx<\infty\,,
		\end{equation*}
		we conclude from~\eqref{e.finitedefect} that
		\begin{equation}\label{e.phasefinitedefect}
			\int_{-\infty}^{-\log R_0}\int_0^{2\pi}
			\bigl\{
			|D_{(s,\theta)}m|^2
			+|\partial_s\psi|^2
			+|\partial_\theta\psi-f_d(\psi)|^2
			\bigr\}\,d\theta\,ds<\infty\,.
		\end{equation}

		\noindent At this stage, we can conclude the proof of~\eqref{e.entireblowdown} by a Gronwall argument. To prepare for this, we note that reflection symmetry
		in~\eqref{e.equivariance} fixes the value of the 
		lifting~$\psi$ along the positive real axis.
		Indeed, setting~$z=r>R_0$ in~\eqref{e.equivariance},
		we obtain
		\begin{equation*}
			u(r)=\pm\overline{u(r)}\,,
		\end{equation*}
		and hence~$u(r)$ is real in the~$\mu_d^+$-equivariant
		case and purely imaginary in the~$\mu_d^-$-equivariant
		case.
		Since~$u$ does not vanish outside~$B_{R_0}$ and
		$v(s,0)=e^{i\psi(s,0)},$ we deduce that
		\begin{equation*}
			\psi(s,0)\in
			\begin{cases}
				\pi\Z & \mbox{in the~$\mu_d^+$-equivariant case},\\
				\frac{\pi}{2}+\pi\Z
				& \mbox{in the~$\mu_d^-$-equivariant case}.
			\end{cases}
		\end{equation*}
		But since~$s\mapsto\psi(s,0)$ is continuous
		on~$(-\infty,-\log R_0)$ and takes values in a
		discrete set, it must be constant.

		\noindent Now, we let~$\Psi$ denote the unique solution of
		\begin{equation*}
			\Psi'=f_d(\Psi),\qquad
			\Psi(0)=\psi(s,0)\,,
		\end{equation*}
		and recall that the map
		$U(\theta):=e^{i(\theta+\Psi(\theta))}$
		is a minimizer to both~\eqref{e.1dprob} and~\eqref{e.H1equi} (thanks to Lemma~\ref{l.equivariantcircle}).
		
		For each~$s<-\log R_0,$ using the Lipschitz regularity of~$f_d$, along with the ODE satisfied by~$\Psi$,  we have
		\begin{equation} \label{e.upgrade}
			|\partial_\theta(\psi-\Psi)|
			\leqslant|\partial_\theta\psi-f_d(\psi)|
			+|f_d(\psi)-f_d(\Psi)|\\
			\leqslant|\partial_\theta\psi-f_d(\psi)|
			+C|\psi-\Psi|\,.
		\end{equation}
		Since~$\psi(s,0)=\Psi(0)$, Gronwall's inequality
		implies that
		\begin{equation*}
			\|\psi(s,\cdot)-\Psi\|_{L^\infty(0,2\pi)}
			\leqslant C
			\int_0^{2\pi}
			|\partial_\theta\psi-f_d(\psi)|\,d\theta\,.
		\end{equation*}
		The estimate~\eqref{e.upgrade} along with the Gronwall inequality upgrades this bound to
		\begin{equation*}
			\|\psi(s,\cdot)-\Psi\|_{H^1(0,2\pi)}^2
			\leqslant C\int_0^{2\pi}
			|\partial_\theta\psi-f_d(\psi)|^2\,d\theta.
		\end{equation*}
		Integrating the preceding
		inequality with respect to~$s$, and using~\eqref{e.phasefinitedefect},
		we obtain
		\begin{equation}\label{e.strongcylinder}
			\int_{-\infty}^{-\log R_0}
			\biggl\{
			\|\psi(s,\cdot)-\Psi\|_{H^1(0,2\pi)}^2
			+\|\partial_s\psi(s,\cdot)\|_{L^2(0,2\pi)}^2
			\biggr\}\,ds<\infty\,. 
		\end{equation}
		To pass from control on~$\psi$ to control on~$v$ or~$u$, we note that~$|v-U|\leqslant|\psi-\Psi|$ and~$|u-U|\leqslant|m-1|+|\psi-\Psi|$. Furthermore, since~$m$ and~$1+\Psi'$ are bounded,
		\begin{align*}
			|\partial_s(u-U)|&\leqslant|\partial_s m|+M|\partial_s\psi|,\\
			|\partial_\theta(u-U)|&\leqslant|\partial_\theta m|+M|\partial_\theta(\psi-\Psi)|+C(|m-1|+|\psi-\Psi|).
		\end{align*}
		Using~\eqref{e.phasefinitedefect},~\eqref{e.strongcylinder} and~$m-1\in L^2$ we obtain
		\begin{equation}\label{e.strongcylindermap}
			\int_{-\infty}^{-\log R_0}\int_0^{2\pi}
			\bigl\{
			|u-U|^2
			+|D_{(s,\theta)}(u-U)|^2
			\bigr\}\,d\theta\,ds<\infty\,.
		\end{equation}
		Now, set~$F(s) := 	\int_0^{2\pi}
		\bigl\{
		|u-U|^2
		+|D_{(s,\theta)}(u-U)|^2
		\bigr\}\,d\theta$. Then the preceding inequality says~$F \in L^1(-\infty,-\log R_0)$, and so for any fixed~$L>0$ we know 
		\begin{equation*}
			0 \leqslant \int_{S-L}^{S+L} F(s)\,ds \leqslant \int_{-\infty}^{S+L} F(s)\,ds \to 0\,, \quad \mbox{ as } S \to -\infty\,. 
		\end{equation*}
		Thus, changing back variables via~$x = e^{-s}\bigl( \cos\theta,\sin\theta)$ on the annulus~$B_{e^L}\setminus B_{e^{-L}}$, we obtain
		\begin{multline} \label{e.H1blowdown}
			\int_{B_{e^L}\setminus B_{e^{-L}}} \bigl| \nabla \bigl( u(Rx) - U(x)\bigr)\bigr|^2 \,dx \\= \int_{-\log R-L}^{-\log R+L} \int_0^{2\pi} |D_{(s,\theta)}(u-U)|^2\,d\theta\,ds 
			\leqslant \int_{-\log R-L}^{-\log R+L} F(s)\,ds \to 0\,,
		\end{multline}
		and
		\begin{multline} \label{e.L2blowdown}
			\int_{B_{e^L}\setminus B_{e^{-L}}}|u(Rx)-U(x)|^2\,dx
			\leqslant e^{2L}\int_{-\log R-L}^{-\log R+L}\int_0^{2\pi}|u-U|^2\,d\theta\,ds\\
			\leqslant e^{2L}\int_{-\log R-L}^{-\log R+L} F(s)\,ds \to 0\,.
		\end{multline}
		As~\eqref{e.H1blowdown}-\eqref{e.L2blowdown} hold for each fixed~$L$, we infer that~$u(R\cdot) \to U(\cdot)$ in~$H^1_{\mathrm{loc}}(\R^2\setminus\{0\})$, where, as usual, we identify~$U$ with its zero-homogeneous extension. 
		
		\smallskip\noindent
		\underline{Step 3. Proof of~\eqref{e.entirepotential}.}
		With Step 2 in hand, the identity~\eqref{e.entirepotential} is simply a consequence of the Pohozaev identity derived in	~\cite[Eq. (5.3)]{KLS}. Rewriting that identity in Euler coordinates yields 
		\begin{multline}\label{e.entirepohozaev}
			2\int_{B_R}W(u)\,dx
			=\int_0^{2\pi}\biggl\{
			R^2W(u)
			+\frac{1+\delta}{2}
			|\partial_\theta u\cdot e_\theta|^2\\
			+\frac{1-\delta}{2}
			|\partial_\theta u\cdot e_r|^2
			-\frac{1+\delta}{2}
			|\partial_su\cdot e_r|^2
			-\frac{1-\delta}{2}
			|\partial_su\cdot e_\theta|^2
			\biggr\}\,d\theta,
		\end{multline}
		where the integrands on the right-hand side
		are evaluated at~$s=-\log R$.
		
		\smallskip \noindent But, by~\eqref{e.strongcylindermap}
		and the finiteness of the potential energy from~\eqref{e.uniformpotential}
		we have
		\begin{equation*}
			\int_{-\infty}^{-\log R_0}\int_0^{2\pi}
			\bigl\{
			|\partial_su|^2
			+|\partial_\theta u-U'|^2
			+e^{-2s}W(u)
			\bigr\}\,d\theta\,ds<\infty.
		\end{equation*}
		Consequently, there exists a sequence~$R_j\to\infty$
		such that
		\begin{equation*}
			\int_0^{2\pi}
			\bigl\{
			|\partial_su|^2
			+|\partial_\theta u-U'|^2
			+R_j^2W(u)
			\bigr\}\big|_{s=-\log R_j}\,d\theta
			\longrightarrow0.
		\end{equation*}
		Letting~$R=R_j\to\infty$ in~\eqref{e.entirepohozaev}, we obtain
		\begin{equation*}
			2\int_{\R^2}W(u)\,dx
			=\int_0^{2\pi}
			\biggl\{
			\frac{1+\delta}{2}|U'\cdot e_\theta|^2
			+\frac{1-\delta}{2}|U'\cdot e_r|^2
			\biggr\}\,d\theta\\
			=\frac12\gamma_d(\delta)\,,
		\end{equation*}
		where in the last line, we used Lemma~\ref{l.equivariantcircle}. 
		Finally, recalling that~$W(u)=\frac14(1-|u|^2)^2,$
		we obtain
		\begin{equation*}
			\int_{\R^2}(1-|u|^2)^2\,dx
			=\gamma_d(\delta)\,,
		\end{equation*}
		completing the proof of the theorem.
	\end{proof}
	\begin{remark}[Quantization of the potential energy]
		\label{r.potentialquantization}
		The identity~\eqref{e.entirepotential} is the
		anisotropic counterpart of the classical
		quantization identity for the potential energy
		of entire solutions of the isotropic
		Ginzburg--Landau system with finite potential
		energy (see~\cite{BMR}).
		Indeed, when~$\delta=0,$ we recover
		\begin{equation*}
			\int_{\R^2}(1-|u|^2)^2\,dx=2\pi d^2.
		\end{equation*}
	\end{remark}
	
	\begin{remark}[Blow-down profiles in the~$|\delta| \to 1$ limit]
		\label{r.degenerateentire}
		Let~$u_\delta^+$ be the family of entire solutions
		constructed in Theorem~\ref{t.entire}, normalized,
		by replacing~$u_\delta^+$ with~$-u_\delta^+$ if
		necessary, so that the corresponding circle
		minimizers have relative phase satisfying
		~$\psi_\delta(0)=0$.
		Combining~\eqref{e.entireblowdown}
		with Proposition~\ref{p.charminlim}, we obtain
		\begin{equation*}
			\lim_{\delta\uparrow1}
			\lim_{R\to\infty}u_\delta^+(R\,\cdot)
			=U_{1,d}^+
			\quad\mbox{in }
			W^{1,p}_{\rm loc}(\R^2\setminus\{0\};\R^2),
			\qquad 1\leqslant p<2,
		\end{equation*}
		where~$U_{1,d}^+(\theta)=e^{i(\theta+\psi_*(\theta))}$,
		and, setting~$\beta=\pi/(2(1-d)),$
		\begin{equation*}
			\psi_*(\theta)
			=-\arcsin\biggl(\frac{\sin\theta}{\sin\beta}\biggr),
			\qquad |\theta|\leqslant\beta,
		\end{equation*}
		extended by the rule
		\begin{equation*}
			\psi_*(\theta+2\beta)=\psi_*(\theta)-\pi.
		\end{equation*}
		The corresponding limiting profile in the
		$\mu_d^-$-equivariant class is obtained by an
		angular translation of the relative phase.
		Thus, in the limit of extreme elastic disparity (anisotropy), the
		blow-downs of entire solutions of the
		anisotropic Ginzburg--Landau system develop
		the square-root type cusps as expressed in
		Proposition~\ref{p.charminlim}.
	\end{remark}

	\appendix
	\section{Proof of the Lifting lemma~\ref{l.lifting}} \label{a.lifting}
	\begin{proof}
		Given the map~$u\in H^1(A_\rho;\mathbb{S}^1)$, we set~$U(s,\theta) = u(F(s,\theta))$, and define the associated current~$j(U):=(U^\perp\cdot U_s,U^\perp\cdot U_\theta) \in L^2$. As~$\partial_\alpha U = j_\alpha(U) U^\perp$ for each of~$\alpha \in \{s,\theta\}$, we know that 
		\begin{equation*}
			\partial_s j_\theta-\partial_\theta j_s=2\det(U_s,U_\theta)=0\,,
		\end{equation*}
		in the sense of distributions. By simply-connectedness of the rectangular domain of~$U$, there exists~$\varphi\in H^1$ with~$\nabla\varphi=j(U)$. A direct computation then yields~$\nabla(e^{-i\varphi}U)=0$. Translating the phase~$\varphi$ by a constant if necessary, we obtain~$U=e^{i\varphi}$. For almost every~$s$, the angular trace is an~$\mathbb{S}^1-$valued~$H^1$ map of degree~$d$. It follows that~$\varphi(s,2\pi)-\varphi(s,0)=2\pi d$. Setting~$\eta:=\varphi-d\theta$ defines a periodic function, and in particular, the function~$\psi=(d-1)\theta+\eta$ has the desired property. 
	\end{proof}
	
	\section{Some calculus lemmas} \label{a.calculus}
	\begin{lemma}
		\label{l.Retah}
		For any~$h_0>0,$ there exists~$\eta_0>0$ depending on~$h_0$ such that if~$0<\eta <\eta_0$, then  setting 
		\begin{equation*}
			R_\eta(h) = \int_0^{2\pi} \frac{\,dt}{\sqrt{a_{1-\eta}(t) \bigl( a_{1-\eta}(t) + h\bigr)}} \,,
		\end{equation*}
		we have 
		\begin{equation}\label{e.Retaest}
			R_\eta(h)
			=\frac{2}{\sqrt{2h}}
			\log\frac{32h}{(h+2)\eta}
			+O_{h_0}\bigl(\eta|\log\eta|\bigr),
		\end{equation}
		uniformly for~$h\geqslant h_0$,
		as~$\eta\to0^+$.
	\end{lemma}
	\begin{proof}
		To prove this lemma, let us note that the identity~$\cos 2t = \frac{1-\tan^2 t}{1+\tan^2t}$ along with the substitution~$x=\tan t$ yield 
		\begin{multline*}
			R_\eta(h) = 4 \int_0^{\frac{\pi}2} \frac{\sec^2 t\,dt}{\sqrt{\bigl( (2-\eta) + \eta \tan^2 t\bigr) \bigl( h+2-\eta + (h+\eta)\tan^2 t \bigr)}} \\
			= 4\int_0^\infty \frac{\,dx}{\sqrt{\bigl((2-\eta) + \eta x^2\bigr)\bigl( h+2 - \eta + (h+\eta)x^2\bigr)}}\,. 
		\end{multline*}
		For brevity, we introduce~$D:= (2-\eta)(h+\eta)$ and~$\tau = \tau(h):= \frac{\eta(h+2-\eta)}{D} \in (0,1)$. Then, the substitution~$x=\sqrt{(h+2-\eta)/(h+\eta)}\,s^{-1}$ reduces the integral on the right-hand side of the last display to
		\begin{equation*}
			R_\eta(h)=\frac4{\sqrt D}\,K_{\tau(h)},
			\qquad
			K_\tau:=\int_0^\infty
			\frac{\,ds}{\sqrt{(1+s^2)(s^2+\tau)}}\,.
		\end{equation*}
		The lemma is then a consequence of the estimate 
		\begin{equation}\label{e.Ktauestimate}
			K_\tau=\log\frac4{\sqrt\tau}
			+O\bigl(\tau|\log\tau|\bigr),
			\qquad \tau\to0^+\,. 
		\end{equation}
		which we focus on proving. Naturally, in light of the logarithmic singularity of the integral~$K_\tau$ in the~$\tau \to 0^+$ limit, we must split the integral into the contribution near~$s=0$ and away: 
		\begin{equation*}
			K_\tau = \Bigl[\int_0^1 + \int_1^\infty \Bigr]\frac{\,ds}{\sqrt{(1+s^2)(s^2+\tau)}} = A + B\,. 
		\end{equation*}
		We will show that
		\begin{align} \label{e.A-est}
			A &= \log \frac{2}{\sqrt{\tau}} + \log \frac{2}{1+\sqrt{2}} + O\Bigl( \tau \log \frac1{\tau} \Bigr)\,,\\ \label{e.B-est}
			B &= \log (1 + \sqrt{2}) + O(\tau)\,. 
		\end{align}
		Consequently,
		\begin{equation*}
			\Bigl|	K_\tau  - \log \frac4{\sqrt{\tau}} \Bigr| = O\Bigl( \tau \log \frac1{\tau}\Bigr)\,,
		\end{equation*}
		as claimed in~\eqref{e.Ktauestimate}. 
		
		\smallskip \noindent 
		\underline{Asymptotic expansion of~$A$:} For the term~$A,$ let us introduce~$w(s) = \frac1{\sqrt{1+s^2}}$, and also note that 
		\begin{equation*}
			\int_0^1 \frac1{\sqrt{s^2+\tau}}\,ds =  \sinh^{-1} \frac1{\sqrt{\tau}} = \log \frac{1 + \sqrt{1+\tau}}{\sqrt{\tau}} \,. 
		\end{equation*}
		Then, we have 
		\begin{align*}
			A &= 	\int_0^1 \frac1{\sqrt{s^2+\tau}}\,ds  + \int_0^1 \frac{w(s) - 1}{\sqrt{s^2+\tau}} \,ds \\
			&= \log \frac{1 + \sqrt{1+\tau}}{\sqrt{\tau}} + \int_0^1 \bigl( w(s) - 1\bigr) \Bigl( \frac1{\sqrt{s^2 + \tau}} - \frac1{s} \Bigr)\,ds + \int_0^1  \frac{w(s)-1}{s}\,ds\\
			&= A_1 + A_2 + A_3\,.
		\end{align*}
		For the last term~$A_3,$ we note 
		\begin{equation*}
			A_3=	\int_0^1 \frac{w(s) - 1}{s}\,ds =  -\log \bigl(1 + \sqrt{1+s^2}\bigr)\Biggr|_{s=0}^1 = \log \frac{2}{1+\sqrt{2}}\,. 
		\end{equation*}
		Finally for the middle term~$A_2,$ we compute 
		\begin{multline*}
			0\leqslant A_2 = \int_0^1 \bigl( w(s)-1\bigr)  \Bigl( \frac1{\sqrt{s^2 + \tau}} - \frac1{s} \Bigr)\,ds  \leqslant \frac12\int_0^1 s^2\Bigl(\frac1s-\frac1{\sqrt{s^2+\tau}}\Bigr)\,ds \\
			= \frac14\Bigl( 1- \sqrt{1+\tau} + \tau \log \frac{1+\sqrt{1+\tau}}{\sqrt{\tau}}\Bigr)\,. 
		\end{multline*}
		The estimate~\eqref{e.A-est} follows by adding these three estimates. 
		
		\smallskip \noindent \underline{Asymptotic expansion of B:} For the tail term~$B$ we note 
		\begin{equation*}
			B= \int_1^\infty \frac{w(s)}{\sqrt{s^2+\tau}}\,ds = \int_1^\infty w(s) \Bigl( \frac1{\sqrt{s^2+\tau}} - \frac1{s}\Bigr)\,ds + \int_1^\infty \frac{w(s)}{s}\,ds\,,
		\end{equation*}
		but similar to earlier, 
		\begin{equation*}
			\int_1^\infty \frac{w(s)}s \,ds = \log \frac{s}{1+\sqrt{1+s^2}} \Biggr|_{s=1}^\infty = \log(1+\sqrt{2})\,,
		\end{equation*}
		and so by the binomial estimate we know
		\begin{equation*}
			|B- \log (1+\sqrt{2}) | \leqslant \int_1^\infty w(s) \Bigl(\frac1s-\frac1{\sqrt{s^2+\tau}}\Bigr) \,ds \leqslant \frac{\tau}2 \int_1^\infty s^{-4}\,ds = \frac{\tau}6\,. 
		\end{equation*}
		This proves~\eqref{e.B-est}, also concluding the proof of~\eqref{e.Ktauestimate}. Elementary algebraic bounds then imply the stated asymptotics on~$R_\eta$. 
	\end{proof}
	
	\bibliographystyle{alpha}
	\bibliography{ref}

@book{Virga,
	title={Variational theories for liquid crystals},
	author={Virga, Epifanio G},
	year={2018},
	publisher={Chapman and Hall/CRC}
}

@article{BGLV,
	title={Compensation effects for anisotropic energies of two-dimensional unit vector fields},
	author={Bronsard, Lia and Golovaty, Dmitry and Lamy, Xavier and Sternberg, Peter},
	journal={arXiv preprint arXiv:2507.17345},
	year={2025}
}

@article{CKP,
	title={Analysis of a Ginzburg--Landau type energy model for smectic C* liquid crystals with defects},
	author={Colbert-Kelly, Sean and Phillips, Daniel},
	journal={Annales de l'Institut Henri Poincar{\'e}. C, Analyse non lin{\'e}aire},
	volume={30},
	number={6},
	pages={1009--1026},
	year={2013}
}

@article{GSV,
	title={A Ginzburg--Landau-Type Problem for Highly Anisotropic Nematic Liquid Crystals},
	author={Golovaty, Dmitry and Sternberg, Peter and Venkatraman, Raghavendra},
	journal={SIAM Journal on Mathematical Analysis},
	volume={51},
	number={1},
	pages={276--320},
	year={2019},
	publisher={SIAM}
}

@article{KLS,
	author  = {Kowalczyk, Micha{\l} and Lamy, Xavier
	and Smyrnelis, Panayotis},
	title   = {Entire vortex solutions of negative degree
	for the anisotropic {Ginzburg--Landau} system},
	journal = {Archive for Rational Mechanics and Analysis},
	volume  = {245},
	number  = {1},
	pages   = {565--586},
	year    = {2022},
	doi     = {10.1007/s00205-022-01794-0}
}

@article{BMR,
	author  = {Brezis, Ha{\"i}m and Merle, Frank
	and Rivi{\`e}re, Tristan},
	title   = {Quantization effects for
	{$-\Delta u=u(1-|u|^2)$} in {$\mathbb R^2$}},
	journal = {Archive for Rational Mechanics and Analysis},
	volume  = {126},
	number  = {1},
	pages   = {35--58},
	year    = {1994}
}

@book {BBH,
	AUTHOR = {Bethuel, Fabrice and Brezis, Ha\"im and H\'elein,
	Fr\'ed\'eric},
	TITLE = {Ginzburg-{L}andau vortices},
	SERIES = {Progress in Nonlinear Differential Equations and their
	Applications},
	VOLUME = {13},
	PUBLISHER = {Birkh\"auser Boston, Inc., Boston, MA},
	YEAR = {1994},
	PAGES = {xxviii+159},
	ISBN = {0-8176-3723-0},
	MRCLASS = {58E20 (35Q55 49-02 58E50 82D50)},
	MRNUMBER = {1269538},
	DOI = {10.1007/978-1-4612-0287-5},
	URL = {https://doi.org/10.1007/978-1-4612-0287-5},
}

@article {GMS,
	AUTHOR = {Golovaty, Dmitry and Mironescu, Petru and Sternberg, Peter},
	TITLE = {Towards an asymptotic analysis of the anisotropic
	{G}inzburg-{L}andau model},
	JOURNAL = {Ann. Fac. Sci. Toulouse Math. (6)},
	FJOURNAL = {Annales de la Facult\'e{} des Sciences de Toulouse.
	Math\'ematiques. S\'erie 6},
	VOLUME = {34},
	YEAR = {2025},
	NUMBER = {5},
	PAGES = {1367--1432},
	ISSN = {0240-2963,2258-7519},
	MRCLASS = {35B40 (35B25 35J20)},
	MRNUMBER = {4982207},
	MRREVIEWER = {Carlos\ Rom\'an},
	DOI = {10.5802/afst.1836},
	URL = {https://doi.org/10.5802/afst.1836},
}

@article {GNSV,
	AUTHOR = {Golovaty, Dmitry and Novack, Michael and Sternberg, Peter and
	Venkatraman, Raghavendra},
	TITLE = {A model problem for nematic-isotropic transitions with highly
	disparate elastic constants},
	JOURNAL = {Arch. Ration. Mech. Anal.},
	FJOURNAL = {Archive for Rational Mechanics and Analysis},
	VOLUME = {236},
	YEAR = {2020},
	NUMBER = {3},
	PAGES = {1739--1805},
	ISSN = {0003-9527,1432-0673},
	MRCLASS = {35J50 (35B25 49J45 82D30)},
	MRNUMBER = {4076075},
	MRREVIEWER = {Xingbin\ Pan},
	DOI = {10.1007/s00205-020-01501-x},
	URL = {https://doi.org/10.1007/s00205-020-01501-x},
}

@article{GNSV2,
	title={Correction to: A Model Problem for Nematic-Isotropic Transitions with Highly Disparate Elastic Constants},
	author={Golovaty, Dmitry and Novack, Michael R and Sternberg, Peter and Venkatraman, Raghavendra},
	journal={Archive for Rational Mechanics and Analysis},
	volume={247},
	number={3},
	pages={47},
	year={2023},
	publisher={Springer},
	doi={10.1007/s00205-023-01879-4}
}
\end{document}